\documentclass[11pt,reqno]{amsart}
\usepackage[a4paper,margin=25.4mm,top=22.5mm,bottom=22.5mm]{geometry}
\usepackage{amsmath,amssymb,amsthm,booktabs,array,tabularx,graphicx,tikz,hyperref}
\hypersetup{hidelinks,pdfdisplaydoctitle=true}
\newtheorem{theorem}{Theorem}[section]
\newtheorem{lemma}[theorem]{Lemma}
\newtheorem{proposition}[theorem]{Proposition}

\theoremstyle{definition}
\newtheorem{definition}[theorem]{Definition}
\theoremstyle{remark}

\newcommand{\Ree}{\operatorname{Re}}
\newcommand{\Imm}{\operatorname{Im}}
\newcommand{\repoURL}{https://github.com/hongxiangharry/mertens-lean-rh}
\newcommand{\repoLink}{\href{\repoURL}{\code{github.com/hongxiangharry/mertens-lean-rh}}}
\ExplSyntaxOn
\NewDocumentCommand{\code}{m}{
  \group_begin:\ttfamily\tl_set:Nx \l_tmpa_tl { \tl_to_str:n {#1} }
  \regex_replace_all:nnN { ([a-z0-9]) ([A-Z]) } { \1\c{allowbreak}\2 } \l_tmpa_tl
  \regex_replace_all:nnN { ( \. | / | \x{5F} ) } { \1\c{allowbreak} } \l_tmpa_tl
  \tl_use:N \l_tmpa_tl \group_end:
}
\ExplSyntaxOff
\numberwithin{equation}{section}
\allowdisplaybreaks[1]
\makeatletter\let\tableinput\@@input\makeatother
\usepackage{xcolor}
\definecolor{linkink}{HTML}{14596A}
\hypersetup{colorlinks=true,allcolors=linkink,bookmarksnumbered=true,bookmarksdepth=3}
\title[An explicit Mertens lower bound in Lean]{A Fewer-Zeta-Zeros Proof of an Explicit Mertens\\Lower Bound for Lean Using the Riemann Hypothesis}
\subjclass[2020]{Primary 11Y35, 11N05. Secondary 11M26, 65T50, 68V15}
\keywords{Prime reciprocal sum, Riemann zeta function, explicit formula, fast Fourier transform, interval arithmetic, Lean}
\hypersetup{pdftitle={A Fewer-Zeta-Zeros Proof of an Explicit Mertens Lower Bound for Lean Using the Riemann Hypothesis}}
\author{Hongxiang Lin}
\address[H. L.]{
  Hangzhou International Innovation Institute,
  Beihang University, Hangzhou, 311121, China}
\email{hongxianglin@buaa.edu.cn}
\begin{document}
\raggedbottom
\begin{abstract}
To make the explicit Mertens lower bound of Bordignon, Johnston, and Starichkova
practical to verify in Lean, we develop a proof using substantially fewer
individually located zeta zeros than a modeled direct formalization of
their argument. Under the Riemann hypothesis we prove the bound for the
sum of reciprocals of primes strictly below any real cutoff above one
trillion. Retaining the positive contribution of higher prime powers in
Abel summation reduces the problem to a one-sided estimate. Near the lower
endpoint we use backward smoothing and bound the contribution of unisolated
zeros. Farther on, shifted power weights let us select individual phases,
each giving a nonnegative saving over the absolute bound. The first two
of five ranges use about two million and about sixty-five thousand
conjugate zero pairs, respectively. The next two use two hundred fifty-six
and four pairs, and the last uses none. We certify the two largest sums
by four-step fast Fourier transforms in fixed-point arithmetic. We compare
the cost of checking zeros with projections for two alternative proofs.
The Lean~4 formalization, verification scripts, and numerical certificate
archive are publicly available at \repoLink.
\end{abstract}
\maketitle
\markboth{Zero data in a Lean proof}{An explicit Mertens lower bound in Lean}
\section{Introduction}\label{sec:intro}
The explicit Mertens lower bound limits how far a sum of prime reciprocals
can fall below $\log\log x+M$, where $M$ is the Meissel--Mertens constant.
For real $x>1$ we write
\[
 P_{\le}(x)=\sum_{p\le x}\frac1p,\qquad P_{<}(x)=\sum_{p<x}\frac1p,\qquad
 M=\gamma_{\mathrm E}+\sum_p\left(\log(1-1/p)+1/p\right).
\]
Here $p$ runs over primes, $\gamma_{\mathrm E}$ is Euler's constant, and
the series for $M$ converges absolutely since its terms are $O(p^{-2})$.
We use natural logarithms and take terminating decimals in bounds as
exact rationals. Set
\[
 X_0=10^{12},\qquad c=2.964\cdot10^{-6},\qquad
 F(x)=\log\log x+M-\frac{c}{\log x}.
\]
The Riemann hypothesis (RH) asserts that every zero $\rho$ of the Riemann
zeta function with $0<\Ree\rho<1$ has real part $1/2$.

\begin{theorem}\label{thm:main}
Assume RH. For every real $x>X_0=10^{12}$,
\[
 P_{<}(x)\ \ge\ F(x)=\log\log x+M-\frac{2.964\cdot10^{-6}}{\log x}.
\]
\end{theorem}

We first prove the inclusive bound $P_{\le}(x)\ge F(x)$ for $x\ge X_0$.
Since $X_0$ is composite, $P_{<}(X_0)=P_{\le}(X_0)\ge F(X_0)$.

\subsection{Lean formalization bottlenecks}\label{sec:bottlenecks}
For all $x\ge2$, Bordignon, Johnston, and Starichkova (BJS)
\cite[Lemma~17, (48), v6]{BJS} proved the inclusive bound
$P_{\le}(x)\ge F(x)$ unconditionally, which implies the strict cutoff for
$x>2$ by a left limit; for $x\ge e^{30}$, Broadbent et al.\ obtain the
smaller coefficient $1.2469\cdot10^{-6}$ \cite[Table~4]{BFKNW}.
Their proof relies on B\"uthe's unconditional explicit-formula estimates
\cite[Theorem~2]{Buthe} and the Chebyshev tables of Broadbent et al.\
(BKLNW) \cite[Table~15]{BKLNW}, which use the verification height
$H_0=2\,445\,999\,556\,030$ (about $10^{13}$ positive ordinates).
Platt and Trudgian \cite{PlattTrudgian} later reached
$3.000\cdot10^{12}$ (about $1.24\cdot10^{13}$ positive ordinates).
Formalizing the BJS argument directly in Lean~4 faces an intractable
computational barrier: certifying the required hundreds of millions to
billions of individually checked zeta zeros exceeds practical CPU time,
memory, and proof-artifact storage limits by orders of magnitude
(Section~\ref{sec:feasibility}).

In light of recent progress on proving the Riemann hypothesis by
Alp\"oge~\cite{Alpoge} and OpenAI~\cite{OpenAI2026}, one can also
specialize the BJS framework under RH by combining a B\"uthe-type zero sum
on $[X_0,2.91\cdot10^{15}]$ with Schoenfeld's conditional bound
$|\theta(x)-x|<\sqrt x\log^2 x/(8\pi)$ \cite[Theorem~10, (6.3)]{Schoenfeld}
for the first Chebyshev function $\theta(x)=\sum_{p\le x}\log p$ and
$x\ge2.91\cdot10^{15}$ (Appendix~\ref{app:buthe-decomp}).
Assuming RH eliminates the outer critical-line verification above the
inner zero-sum cutoff height $T$ and
replaces BKLNW above $2.91\cdot10^{15}$ by a zero-free analytic estimate,
but it leaves the imaginary parts of the zeros undetermined.
On $[X_0,2.91\cdot10^{15}]$, B\"uthe's two-sided error tolerance
near $X_0$ still requires roughly $1.44\cdot10^8$ positive ordinates,
where each positive ordinate $\gamma>0$ is the imaginary part of a
conjugate zero pair $\tfrac12\pm i\gamma$, and this count increases past
$10^9$ conjugate zero pairs at larger $x$.
Consequently, the B\"uthe--Schoenfeld route remains unfriendly to Lean~4
formalization, still demanding tens of thousands of CPU core-hours and
prohibitive proof-artifact storage even on short windows near $X_0$.

\subsection{Proof strategy}\label{sec:strategy}
To overcome these bottlenecks in Lean~4, we replace the two-sided
Chebyshev estimates in Abel summation with a \emph{one-sided} reduction
that retains the positive contribution of higher prime powers.
Recall $\theta(x)=\sum_{p\le x}\log p$, define the second Chebyshev function
\[
 \psi(x)=\sum_{p^j\le x,\,j\ge1}\log p,
\]
and introduce four main breakpoints $X_1,\ldots,X_4$ and an auxiliary
cutoff $X_5$ for the final range
\[
 (X_1,X_2,X_3,X_4,X_5)=10^{14}\cdot(0.4,\,1.04,\,1.18098,\,1.21830,\,1.26).
\]
Retaining the positive integral of $\psi(t)-\theta(t)$ offsets a deficit
at the endpoint $x$, so Theorem~\ref{thm:main} reduces to the following
one-sided bounds.

\begin{theorem}\label{thm:intermediate}
Assume RH. Then
\[
\begin{aligned}
 x-\psi(x)&\le cx+0.83865\sqrt x &&(X_0\le x\le X_4),\\
 x-\theta(x)&\le cx+1.85585\sqrt x &&(x\ge X_4-1).
\end{aligned}
\]
\end{theorem}

The conceptual gain is twofold. First, the normalized allowance
$(x-\psi(x))/\sqrt x\le c\sqrt x+0.83865$ starts at $3.80265$ at $X_0$
(compared with B\"uthe's two-sided tolerance $0.94$) and grows linearly
with $\sqrt x$. This slack lowers the required zero height near $X_0$ by
more than an order of magnitude and moves the zero-free analytic tail down
from $2.91\cdot10^{15}$ to $X_4=1.21830\cdot10^{14}$.
Second, because Theorem~\ref{thm:intermediate} is one-sided, we never need
Turing-method completeness tests\footnote{In numerical zero computations,
sign changes of Hardy's $Z$-function certify that a zero lies in each
bracket on the critical line $\Ree(s)=\frac12$, but cannot by themselves
rule out missed zeros---for example, closely spaced pairs whose sign
changes go undetected, multiple zeros, or (without RH) zeros off the
critical line. Turing's method \cite{Trudgian,PlattTrudgian} provides the
complementary completeness check that no zeros up to a given height have
been omitted.} for the zero list. Near $X_0$, backward
smoothing controls the infinite tail while an explicit zero-counting bound
combined with the inverse-square zero mass bounds any unisolated zeros.
Farther on, shifted power weights start from an absolute spectral bound
and subtract a nonnegative \emph{selective phase saving} for each chosen
conjugate zero pair $\frac12\pm i\gamma$; any valid finite subset of zeros
yields a rigorous upper bound.

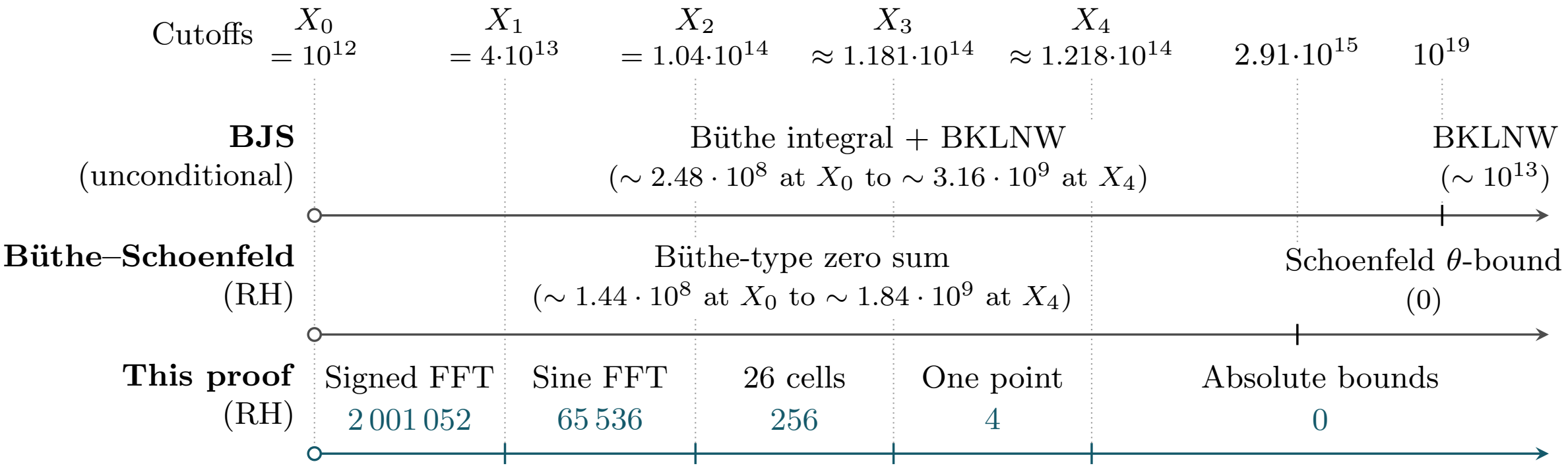
\begin{figure}[htb]
\centering
\begin{tikzpicture}[
  x=.0096\linewidth,y=1pt,font=\footnotesize,inner sep=0pt,outer sep=0pt,
  route/.style={anchor=east,align=right},
  cutoff/.style={align=center,anchor=south},
  method/.style={align=center,fill=white,inner sep=1.5pt},
  axis/.style={line width=.65pt,-stealth},
  tick/.style={line width=.65pt},
  guide/.style={black!38,densely dotted}]
% Horizontal positions are schematic and separate the cutoff labels cleanly.
\node[route] at (16,120) {Cutoffs};
\foreach \pos/\lab/\bottom in {
   20/{$X_0$\\[-1pt]{\scriptsize$=10^{12}$}}/0,
   32.5/{$X_1$\\[-1pt]{\scriptsize$=4{\cdot}10^{13}$}}/0,
   45/{$X_2$\\[-1pt]{\scriptsize$=1.04{\cdot}10^{14}$}}/0,
   58/{$X_3$\\[-1pt]{\scriptsize$\approx1.181{\cdot}10^{14}$}}/0,
   71/{$X_4$\\[-1pt]{\scriptsize$\approx1.218{\cdot}10^{14}$}}/0,
   84.5/{$2.91{\cdot}10^{15}$}/34,
   94/{$10^{19}$}/68}{
  \node[cutoff] at (\pos,111) {\lab};
  \draw[guide] (\pos,107)--(\pos,\bottom);
}
\foreach \level/\ink in {68/black!70,34/black!70,0/linkink}{
  \draw[axis,\ink] (20,\level)--(101,\level);
  \draw[tick,\ink,fill=white] (20,\level) circle (1.8pt);
}
\node[route] at (18.75,84) {\textbf{BJS}\\(unconditional)};
\node[route] at (18.75,50) {\textbf{B\"uthe--Schoenfeld}\\(RH)};
\node[route] at (18.75,16) {\textbf{This proof}\\(RH)};
\draw[tick] (94,65)--(94,71);
\draw[tick] (84.5,31)--(84.5,37);
\foreach \pos in {32.5,45,58,71}
  \draw[tick,linkink] (\pos,-3)--(\pos,3);
\node[method] at (57,84) {B\"uthe integral + BKLNW\\{\scriptsize ($\sim2.48\cdot10^8$ at $X_0$ to $\sim3.16\cdot10^9$ at $X_4$)}};
\node[method] at (97.5,84) {BKLNW\\{\scriptsize ($\sim10^{13}$)}};
\node[method] at (52,50) {B\"uthe-type zero sum\\{\scriptsize ($\sim1.44\cdot10^8$ at $X_0$ to $\sim1.84\cdot10^9$ at $X_4$)}};
\node[method] at (92.8,49) {Schoenfeld $\theta$-bound\\{\scriptsize ($0$)}};
\foreach \pos/\lab/\count in {
   26.25/{Signed FFT}/{2\,001\,052},
   38.75/{Sine FFT}/{65\,536},
   51.5/{26 cells}/256,
   64.5/{One point}/4,
   86/{Absolute bounds}/0}{
  \node[method] at (\pos,16) {\lab\\[1pt]\textcolor{linkink}{$\count$}};
}
\end{tikzpicture}
\caption{Comparison of ranges and zeta-zero requirements across three routes.}
\label{fig:one}
\end{figure}

Figure~\ref{fig:one} contrasts the interval decompositions and
conjugate zero-pair counts of the three routes across $x>X_0$. In our proof,
as $c\sqrt x$ grows across the five ranges, the number of individually
located conjugate zero pairs drops rapidly from $2\,001\,052$ on $[X_0,X_1]$
to $65\,536$ on $[X_1,X_2]$, $256$ on $[X_2-1,X_3]$, $4$ on $[X_3-1,X_4]$,
and finally $0$ on $[X_4-1,\infty)$, where shifted and then unshifted power
weights require no individual zeros at all. To verify the two largest sums in
Lean~4, we replace direct pointwise evaluation by degree-six
Anderson--Dahleh Taylor binning \cite{AD} and four-step fixed-point fast
Fourier transforms (FFTs) certified in exact integer arithmetic, building
on the Lean zero checker of Mercuri and Mehta \cite{Mercuri} and
Sutherland's power-weight formalization \cite{Sutherland}. For earlier
formal work on the prime number theorem see Avigad et al.~\cite{ADGR}.

The rest of the paper is organized as follows.
Section~\ref{sec:abel-reduction} reduces Theorem~\ref{thm:main} to
Theorem~\ref{thm:intermediate}.
Section~\ref{sec:analytic} develops the backward-smoothed zero sum and
shifted power-weight inequalities with selective phase savings.
Section~\ref{sec:fourier} establishes the certified fixed-point FFT
framework for evaluating trigonometric sums on real intervals.
Section~\ref{sec:ranges} proves Theorem~\ref{thm:intermediate} across the
five ranges and deduces Theorem~\ref{thm:main}.
Section~\ref{sec:verification} describes the Lean~4 formalization and
presents multi-window numerical experiments comparing the computational
requirements of the three routes.
Section~\ref{sec:discussion} discusses comparability caveats, the role of
the Riemann hypothesis, and broader implications.
Appendix~\ref{app:buthe} outlines the interval decomposition and
zero-certification structure of the BJS and B\"uthe--Schoenfeld routes.
\section{Reduction to One-Sided Chebyshev Bounds}\label{sec:abel-reduction}
For $t>1$, set $E(t)=P_{\le}(t)-\log\log t-M$, $w(t)=1/(t\log t)$, and
$g(t)=-w'(t)=(1+1/\log t)/(t^2\log t)>0$.
\begin{lemma}[{Abel summation, \cite[Eq.~(4.20), p.~74]{RS}}]\label{lem:abel-identity}
For $x\ge2$,
\begin{equation}\label{eq:abel-identity}
 E(x)=(\theta(x)-x)w(x)+\int_x^\infty(t-\theta(t))g(t)\,dt .
\end{equation}
\end{lemma}
\begin{proof}
Integrate $w$ against $d(\theta(t)-t)$ on $(x,T]$.
The jumps give $P_{\le}(T)-P_{\le}(x)$ and the continuous part gives
$-\log\log T+\log\log x$. Integrating by parts and letting $T\to\infty$
gives the formula since $E(T)\to0$ and $\theta(T)=O(T)$ \cite{RS}.
\end{proof}

Since $g(t)>0$, a deficit lowers the endpoint term but raises the
integral. Writing $t-\theta(t)=(t-\psi(t))+(\psi(t)-\theta(t))$,
we bound the prime-power contribution from below in the integral
and from above at the endpoint.

\subsection{Zero-mass and spectral estimates}
Sum over nontrivial zeros $\rho$ with multiplicities, write
$\gamma_\rho=\Imm\rho$, and put
$W(v)=\sum_\rho(|\rho|\sqrt{v^2+\gamma_\rho^2})^{-1}$ for $v>0$.

\begin{lemma}[Inverse-square zero mass]\label{lem:abel-zero-mass}
Under RH there are no real nontrivial zeros, and
\begin{equation}\label{eq:abel-zero-mass}
\begin{aligned}
 \sum_\rho\frac1{|\rho|^2}
   &=2+\gamma_{\mathrm E}-\log(4\pi)<0.0462,\\
 \sum_{\gamma_\rho>0}\frac1{|\rho|^2}
   &=1+\tfrac12\bigl(\gamma_{\mathrm E}-\log(4\pi)\bigr)<0.0230958.
\end{aligned}
\end{equation}
In particular, $|\rho|^{-1}<0.152$ for every such zero.
\end{lemma}
\begin{proof}
By Nicolas \cite[Eq.~(1.3)]{Nicolas},
\[
 \beta=\sum_\rho\frac1{\rho(1-\rho)}
 =2+\gamma_{\mathrm E}-\log(4\pi)=0.0461914179\ldots .
\]
Under RH, $\rho=\tfrac12+i\gamma_\rho$ and $1-\rho=\overline\rho$.
A real zero would contribute $4$ to this positive sum. Conjugation
therefore splits the mass equally between the two half-planes, and
$|\rho|^{-2}\le\beta/2<0.0230958<0.152^2$.
\end{proof}

The mass bound gives absolute convergence of $W(v)$. We refine
Sutherland's integral estimate~\cite{Sutherland}.
\begin{lemma}[Spectral estimate]\label{lem:spectrum}
Assume RH. For $v\ge50$, $vW(v)\le\log^2(v/\pi)/(2\pi)+0.25$.
For $v\ge1000$ the constant can be reduced to $0.2462$. In particular,
for $k\ge1000$ and $v=k+1/2$,
\begin{equation}\label{eq:tail-spectrum}
 \sum_\rho\left|\frac{k}{\rho(\rho+k)}\right|
   =kW(v)\le vW(v)\le\frac{\log^2(v/\pi)}{2\pi}+0.2462 .
\end{equation}
\end{lemma}
\begin{proof}
The equality in \eqref{eq:tail-spectrum} follows from
$|\rho+k|^2=v^2+\gamma_\rho^2$. For $u\ge9$, write
$\sigma=u+\tfrac12$ and
$\xi(s)=\tfrac12s(s-1)\pi^{-s/2}\Gamma(s/2)\zeta(s)$. Then
\begin{equation}\label{eq:resolvent}
 \sum_\rho\frac{u}{u^2+\gamma_\rho^2}
 =\frac{\xi'(\sigma)}{\xi(\sigma)}
 \le\frac12\log\frac{u}{2\pi}+\frac{1.783}{u}.
\end{equation}
By Titchmarsh \cite[Ch.~II, \S2.12, (2.12.5)]{Titchmarsh}, $\xi$ is entire
of order one and $\xi(s)=\xi(1-s)$. In the Hadamard factorization of
$\xi(\tfrac12+u)$ the zeros occur in pairs $\pm i\gamma_\rho$ with
$\gamma_\rho>0$ by RH and Lemma~\ref{lem:abel-zero-mass}. Since
$\gamma_\rho^2=|\rho|^2-1/4>|\rho|^2/2$, \eqref{eq:abel-zero-mass}
gives $\sum_\rho\gamma_\rho^{-2}<\infty$. Hence the paired product
converges locally uniformly. The exponential factors of each pair
cancel, and evenness makes the remaining exponential factor constant. Thus
\[
 \xi(\tfrac12+u)=\xi(\tfrac12)
 \prod_{\gamma_\rho>0}(1+u^2/\gamma_\rho^2).
\]
Logarithmic differentiation gives the equality in \eqref{eq:resolvent}.
The Dirichlet series gives $\zeta'(\sigma)/\zeta(\sigma)\le0$.
To bound $(\log\Gamma)'(z)$ for $z>0$, apply the trapezoidal rule
to the convex function $1/(z+t)$, obtaining
\[
 \log\frac{z+n}{z}\le
 \sum_{j=0}^{n-1}\frac1{z+j}-\frac1{2z}+\frac1{2(z+n)} .
\]
Rearranging and using Euler's limit
$(\log\Gamma)'(z)=\lim_{n\to\infty}(\log n-\sum_{j=0}^{n-1}1/(z+j))$
gives $(\log\Gamma)'(z)\le\log z-1/(2z)$. Logarithmic differentiation
of the definition of $\xi$ now yields
\[
 \frac{\xi'(\sigma)}{\xi(\sigma)}
 \le\frac1{2\sigma}+\frac1{\sigma-1}+\frac12\log\frac{\sigma}{2\pi}.
\]
After using $\log(\sigma/u)\le1/(2u)$, the remainder in
\eqref{eq:resolvent}, multiplied by $u$, is at most
\[
 \frac{u}{2\sigma}+\frac{u}{\sigma-1}+\frac14
 =\frac74+\frac1{2(u-1/2)}-\frac1{4(u+1/2)}\le1.783,
\]
as the expression decreases for $u\ge9$.

To recover the product of square roots in $W(v)$, put
$P=|\rho|$, $V=\sqrt{v^2+\gamma_\rho^2}$ and use
\[
 \frac{\pi}{2PV}=\int_0^\infty\frac{ds}{V^2+P^2s^2}.
\]
Dividing the denominator by $1+s^2$ gives
$\gamma_\rho^2+v^2/(1+s^2)+s^2/(4(1+s^2))$. To apply \eqref{eq:resolvent} with
$u=v/\sqrt{1+s^2}$, substitute $s=(1-t^2)/(2t)$.
With the orientation reversed, the antiderivative becomes
\[
 G_\rho(t)=-\frac1{PV}\arctan\frac{P(1-t^2)}{2Vt},\qquad 0<t\le1.
\]
The increment from $0^+$ to $1$ is $\pi/(2PV)$. Put $\eta=5/v$.
The function $u(t)=2vt/(1+t^2)$ increases on $(0,1]$ since
$u'(t)=2v(1-t^2)/(1+t^2)^2$. Hence
\[
 u(t)\ge u(\eta)=\frac{10}{1+25/v^2}\ge\frac{10}{1.01}>9.9>9
 \qquad(\eta\le t\le1,\ v\ge50).
\]
Writing $u=u(t)$, differentiation gives
\[
 0\le G_\rho'(t)
 =\frac{2(1+t^2)}
 {(1+t^2)^2(u^2+\gamma_\rho^2)+(1-t^2)^2/4}
 \le\frac{u}{vt(u^2+\gamma_\rho^2)} .
\]
By \eqref{eq:resolvent}, any finite sum of these derivatives is bounded by
\[
 \frac{\log(vt/\pi)-\log(1+t^2)}{2vt}
 +\frac{1.783(1+t^{-2})}{2v^2}.
\]
For $z\ge0$, $\log(1+z)\ge 2z/(2+z)$ by differentiation, and
\[
 \frac{2z}{2+z}-(0.96z-0.32z^2)=
                 \frac{0.32z(z-1/2)^2}{2+z}\ge0 .
\]
Taking $z=t^2$ bounds the sum by $p'(t)$, where
\[
 p(t)=\frac{\log^2(vt/\pi)}{4v}
 +\frac{1.783(t-t^{-1})}{2v^2}-\frac{0.24t^2-0.04t^4}{v}.
\]
Integrate over $[\eta,1]$. The missing increment for each zero is
\[
 \frac{\pi}{2PV}+G_\rho(\eta)
 =\frac1{PV}\arctan\frac{2V\eta}{P(1-\eta^2)}
 \le\frac{2\eta}{P^2(1-\eta^2)} .
\]
Taking the supremum over finite sums and using \eqref{eq:abel-zero-mass}
gives $\pi W(v)/2\le p(1)-p(\eta)+0.0462(2\eta)/(1-\eta^2)$.
Substituting $\eta=5/v$, using $\log(5/\pi)>0.464$ and dropping
the term $-25/v^4$ gives
\[
 \frac{\pi vW(v)}2-\frac{\log^2(v/\pi)}4
 \le\frac{0.462}{1-25/v^2}-0.0217-\frac{0.464^2}4+\frac{1.5425}{v^2}.
\]
The right side decreases for $v\ge50$, since $1-25/v^2$ increases
and $v^{-2}$ decreases. Multiplying by $2/\pi$ and using $\pi>3.14159$
gives less than $0.24942<0.25$ at $v=50$ and less than
$0.24605<0.2462$ at $v=1000$.
\end{proof}

\subsection{Power-weight bounds from the integrated explicit formula}
\begin{proposition}[Power weights]\label{prop:power-weight}
Assume RH. For integers $y\ge2$ and odd $k>2$, put $v_\pm=k\pm1/2$. Then
\begin{equation}\label{eq:sutherland-inputs}
\begin{aligned}
 y-\psi(y)&\le \frac{y}{k+1}+(\sqrt y+1)\,kW(v_+)+3,\\
 \psi(y)-y&\le \frac{y}{k-1}+\sqrt y\,kW(v_-)+3,\\
 vW(v)&\le \frac{\log^2(v/\pi)}{2\pi}+\frac9{20}
         \qquad(v\ge50).
\end{aligned}
\end{equation}
\end{proposition}
\begin{proof}
Sutherland's Lean formalization~\cite{Sutherland} uses Perron's
formula for real $k>2$, excluding even integers for the lower weight.
For odd integers we derive both bounds directly from Ingham's
formula~\cite[Ch.~IV, \S4, Theorem~28]{Ingham}. For $t>1$,
\[
 \psi_1(t)=\int_0^t\psi(u)\,du
 =\tfrac12t^2-t\log(2\pi)+C_*-Q(t)+E_{\mathrm{triv}}(t),
\]
where $C_*$ is independent of $t$ and
\[
 Q(t)=\sum_\rho\frac{t^{\rho+1}}{\rho(\rho+1)},\qquad
 E_{\mathrm{triv}}(t)=-\sum_{j\ge1}\frac{t^{1-2j}}{2j(2j-1)} .
\]
Indeed, the trivial zeros contribute the integrand
\[
 -\tfrac12\log(1-t^{-2})=\sum_{j\ge1}\frac{t^{-2j}}{2j}
 =E_{\mathrm{triv}}'(t)>0 .
\]
Integrate termwise on compact subintervals of $(1,\infty)$,
absorbing the constant in $C_*$.
The derivative is unbounded at $1^+$ but locally integrable there,
since $1-t^{-2}=(t-1)(t+1)/t^2$. The series for the primitive
converges uniformly on $[1,\infty)$ by comparison with
$\sum_{j\ge1}1/(2j(2j-1))$. Thus $E_{\mathrm{triv}}$ increases
from $E_{\mathrm{triv}}(1)=-\sum_{j\ge1}(1/(2j-1)-1/(2j))=-\log2$
to $0$.

Under RH, $|\rho+1|>|\rho|$ and $|t^{\rho+1}|=t^{3/2}$, so
\eqref{eq:abel-zero-mass} gives $|Q(t)|\le0.0462\,t^{3/2}$ and
absolute uniform convergence on each $[1,y]$. Conjugation makes
$Q(t)$ real. Thus the formula extends continuously to $\psi_1(1)=0$.

Let $\Lambda$ be the von Mangoldt function, given by $\Lambda(p^j)=\log p$
for prime powers $p^j$ with $j\ge1$ and $\Lambda(n)=0$ otherwise, so that
$\psi(x)=\sum_{1\le n\le x}\Lambda(n)$.
Put $Q_k(s)=k(y^s-y^{-k})/(s(s+k))$ for $s\ne0,-k$ and set
\[
 S_k^-(y)=\sum_{1\le n<y}\Lambda(n)\bigl(1-(n/y)^k\bigr),\qquad
 S_k^+(y)=\psi(y)+\sum_{n>y}\Lambda(n)(y/n)^k .
\]
Then $S_k^-(y)\le\psi(y)\le S_k^+(y)$. We claim that
\begin{align*}
 S_k^-(y)&=Q_k(1)-(1-y^{-k})\log(2\pi)
            -\sum_\rho Q_k(\rho)-\sum_{j\ge1}Q_k(-2j),\\
 S_k^+(y)&=\frac{ky}{k-1}-\log(2\pi)
            -\sum_\rho\frac{k y^\rho}{\rho(k-\rho)}
            +ky^k\int_y^\infty E_{\mathrm{triv}}'(t)t^{-k-1}\,dt .
\end{align*}
All series converge absolutely, and $Q_k(-2j)<0$ for $j\ge1$.

For the lower weight, interchange the finite sum and the integral to get
\[
 S_k^-(y)=\frac{k}{y^k}\sum_{1\le n<y}\Lambda(n)\int_n^y t^{k-1}\,dt
 =\frac{k}{y^k}\int_1^y\psi(t)t^{k-1}\,dt .
\]
Since $\psi_1$ is locally absolutely continuous with derivative $\psi$
almost everywhere, integration by parts for $0<\varepsilon<y-1$ gives
\[
 \frac{k}{y^k}\int_{1+\varepsilon}^y\psi(t)t^{k-1}\,dt
 =\frac{k}{y^k}\left(
 [t^{k-1}\psi_1(t)]_{1+\varepsilon}^y
 -(k-1)\int_{1+\varepsilon}^y\psi_1(t)t^{k-2}\,dt\right).
\]
Let $\varepsilon\downarrow0$ by continuity. Uniform convergence on
$[1,y]$ permits termwise substitution. Although $\psi_1(1)=0$, we
retain each term at the lower endpoint. The constant $C_*$ cancels since
$[t^{k-1}]_1^y=(k-1)\int_1^y t^{k-2}\,dt$.
More generally, the contribution of $t^{s+1}$ for $s\ne-k$ is
\[
 \frac{k}{y^k}(y^{s+k}-1)\left(1-\frac{k-1}{s+k}\right)
 =\frac{k(s+1)}{s+k}(y^s-y^{-k}).
\]
Thus $t^2/2$ gives $Q_k(1)$ and $-t\log(2\pi)$ gives
$-(1-y^{-k})\log(2\pi)$. Each term $-t^{s+1}/(s(s+1))$, with
$s=\rho$ or $s=-2j$, gives $-Q_k(s)$. This proves the first identity.
Since $k$ is odd, $k-2j$ is nonzero and has the sign of
$y^{-2j}-y^{-k}$. Hence
\[
 -Q_k(-2j)=\frac{k(y^{-2j}-y^{-k})}{2j(k-2j)}>0,\qquad
 |Q_k(-2j)|\le\frac{k y^{-k}}{2j(2j-k)}\quad(2j>k).
\]
The latter bound is $O_{k,y}(j^{-2})$ as $j\to\infty$.
In Section~\ref{sec:analytic} we retain individual zero phases in
$S_k^-(y)$. Here $|\rho+k|^2=v_+^2+\gamma_\rho^2$ gives
$\sum_\rho|Q_k(\rho)|\le(\sqrt y+y^{-k})kW(v_+)$.
Since $S_k^-(y)\le\psi(y)$, we may discard the negative sum
$\sum_{j\ge1}Q_k(-2j)$ in $y-S_k^-(y)$ to obtain
\[
 y-\psi(y)\le\frac{y}{k+1}+\frac{k}{k+1}y^{-k}
 +(1-y^{-k})\log(2\pi)+\sum_\rho|Q_k(\rho)|.
\]
Now $y^{-k}\le1$ and $\log(2\pi)<2$ give the first bound in
\eqref{eq:sutherland-inputs}.

For the upper weight, $\theta(t)=O(t)$ gives
$\psi(t)=\theta(t)+O(\sqrt t\log t)=O(t)$ by summing over exponents
$2\le j\le\log t/\log2$. Tonelli's theorem gives
\[
 ky^k\int_y^\infty\psi(t)t^{-k-1}\,dt
 =\psi(y)+ky^k\sum_{n>y}\Lambda(n)\int_n^\infty t^{-k-1}\,dt
 =S_k^+(y),
\]
and the integral is finite. Integrating by parts on $[y,T]$ gives
\[
 ky^k\int_y^T\psi(t)t^{-k-1}\,dt
 =ky^k\left([t^{-k-1}\psi_1(t)]_y^T
       +(k+1)\int_y^T\psi_1(t)t^{-k-2}\,dt\right).
\]
Here $\psi_1(t)=O(t^2)$, so the term at $T$ is $O_{k,y}(T^{1-k})=o(1)$.
We may let $T\to\infty$ and integrate $Q$ termwise since
\[
 \sum_\rho\frac1{|\rho|^2}\int_y^\infty t^{3/2}t^{-k-2}\,dt<\infty .
\]
For $\Ree s<k$ the contribution of $t^{s+1}$ is now
\[
 ky^k\left(-y^{s-k}+\frac{k+1}{k-s}y^{s-k}\right)
 =\frac{k(s+1)y^s}{k-s}.
\]
Taking $s=-1,0,1$ gives respectively $0$, $-\log(2\pi)$ and
$ky/(k-1)$ after inserting the coefficients of the polynomial terms.
Each term of $-Q$ gives $-ky^\rho/(\rho(k-\rho))$.
For $E_{\mathrm{triv}}$ we reverse the integration by parts, using
$|E_{\mathrm{triv}}|\le\log2$ at infinity. This gives
\[
 -y^{-k-1}E_{\mathrm{triv}}(y)
 +(k+1)\int_y^\infty E_{\mathrm{triv}}(t)t^{-k-2}\,dt
 =\int_y^\infty E_{\mathrm{triv}}'(t)t^{-k-1}\,dt ,
\]
which after multiplication by $ky^k$ completes the second identity.

The weight $ky^k t^{-k-1}$ has integral one on $[y,\infty)$, and
$E_{\mathrm{triv}}'$ decreases there. Hence
\[
 0<ky^k\int_y^\infty E_{\mathrm{triv}}'(t)t^{-k-1}\,dt
 \le E_{\mathrm{triv}}'(y)\le\tfrac12\log(4/3)<0.15<\log(2\pi).
\]
Since $|k-\rho|^2=v_-^2+\gamma_\rho^2$, we obtain
\[
 \psi(y)-y\le S_k^+(y)-y
 \le\frac{y}{k-1}+\sum_\rho\left|\frac{k y^\rho}{\rho(k-\rho)}\right|
 =\frac{y}{k-1}+\sqrt y\,kW(v_-).
\]
Thus the second bound holds even without the additive $3$.
Lemma~\ref{lem:spectrum} gives the last bound since $0.25<9/20$.
We retain $3$ and $9/20$ in \eqref{eq:sutherland-inputs} to match
Sutherland's Lean formalization~\cite{Sutherland}.
\end{proof}

\subsection{Prime-power contributions and the Abel integral}
\begin{lemma}[Bounds for the prime-power contribution]\label{lem:abel-prime-powers}
Assume RH and let $t\ge X_0$. Then
$\psi(t)-\theta(t)\ge0.99346\sqrt t$. For every $Q_0>0$ with $Q_0^6\le t$,
\begin{equation}\label{eq:abel-prime-power-upper}
 \psi(t)-\theta(t)\le b_{\mathrm{pp}}(Q_0)\sqrt t,\qquad
 b_{\mathrm{pp}}(Q_0)=1.00654+\frac{1.0358}{Q_0}+0.000301392 .
\end{equation}
\end{lemma}
\begin{proof}
We first bound the relative error of $\psi$ at the square, cube and
fifth roots of $t$. For $k=601,101$ the last line of
\eqref{eq:sutherland-inputs} gives
\[
 \max_{\pm} kW(v_\pm)
 \le\frac{k}{v_-}\left(\frac{\log^2(v_+/\pi)}{2\pi}+0.45\right)
 \le\alpha_k,\qquad (\alpha_{601},\alpha_{101})=(4.859,2.514),
\]
using $\pi>3.1415$ and the respective log bounds $5.26,3.59$.
For $u\ge2$ take $y=\lfloor u\rfloor$. Since $\psi(u)=\psi(y)$
and $u-y<1$, the first two lines give, for $0<r\le\sqrt u$,
\[
 \frac{|\psi(u)-u|}{u}\le\frac1{k-1}+\frac{\alpha_k}{r}+
 \frac{\alpha_k+4}{r^2}.
\]
Taking
$(k,r)=(601,1000)$, $(101,100)$, and $(101,15.8)$ (with
$15.8^2=249.64<250$) yields
\begin{equation}\label{eq:abel-root-bounds}
\begin{aligned}
 |\psi(u)-u|&\le 0.00654\,u &&(u\ge10^6),\\
 |\psi(u)-u|&\le 0.0358\,u  &&(u\ge10^4),\\
 |\psi(u)-u|&\le 0.196\,u   &&(u\ge250).
\end{aligned}
\end{equation}

Since $\sqrt t\ge10^6$, the first bound of \eqref{eq:abel-root-bounds}
gives
\[
 \psi(t)-\theta(t)
 =\sum_{\substack{p^j\le t\\j\ge2}}\log p
 \ge\sum_{\substack{p^{2m}\le t\\m\ge1}}\log p
 =\psi(\sqrt t)
 \ge0.99346\sqrt t .
\]

For the upper bound we use Costa Pereira's inequality
\cite[Theorem~1, (1)]{CostaPereira}, as in \cite[proof of Lemma~9]{BKLNW},
\[
 \psi(t)-\theta(t)\le\psi(t^{1/2})+\psi(t^{1/3})+\psi(t^{1/5}).
\]
A proof by counting exponents is convenient in Lean.
Let $\mathcal D=\{2,3,5\}$. For each integer $j\ge1$,
$\lfloor j/r\rfloor+1\ge(j+1)/r$ for every $r\in\mathcal D$. Thus
\[
 \sum_{r\in\mathcal D}\lfloor j/r\rfloor
 \ge \frac{31}{30}(j+1)-3
 =j-2+\frac{j+1}{30}>j-2 .
\]
The sum is an integer, hence at least $j-1$. For each $p\le t$ let
$j_p=\lfloor\log t/\log p\rfloor$. Then $\lfloor j_p/r\rfloor$
counts the exponents $m\ge1$ for which $p^{rm}\le t$. Consequently
\[
 \psi(t)-\theta(t)
 =\sum_{p\le t}(j_p-1)\log p
 \le\sum_{r\in\mathcal D}\psi(t^{1/r}).
\]
Here $t^{1/3}\ge10^4$ and $t^{1/5}>250$ since $250^5<X_0$.
Applying \eqref{eq:abel-root-bounds} to the three roots and dividing
by $\sqrt t$ gives
\[
 \frac{\psi(t)-\theta(t)}{\sqrt t}
 \le 1.00654+1.0358\,t^{-1/6}+1.196\,t^{-3/10}.
\]
Now $t^{-1/6}\le1/Q_0$ and $t^{-3/10}\le10^{-18/5}<0.000252$.
Since $1.196\cdot0.000252=0.000301392$, this proves
\eqref{eq:abel-prime-power-upper}.
\end{proof}

For $t>1$, put $K(t)=\sqrt t\,w(t)=1/(\sqrt t\log t)$.
\begin{lemma}[Weighted lower bound]\label{lem:abel-weighted-lower}
Assume RH. For real $X_0\le s\le T$,
\begin{equation}\label{eq:abel-weighted-finite}
 \int_s^T(t-\theta(t))g(t)\,dt
 \ge 1.85585K(s)-1.98266K(T).
\end{equation}
Consequently, $\int_s^\infty(t-\theta(t))g(t)\,dt\ge1.85585K(s)$.
\end{lemma}
\begin{proof}
Split $t-\theta(t)=(\psi(t)-\theta(t))+(t-\psi(t))$ and write
$\ell=\log t\ge\log X_0=12\log10>27.63=:\ell_0$. Since
$-K'(t)=(\ell+2)/(2t^{3/2}\ell^2)$, the ratio
$\sqrt t\,g(t)/(-K'(t))=2(\ell+1)/(\ell+2)=2-2/(\ell+2)$ increases
with $\ell$. By Lemma~\ref{lem:abel-prime-powers} and
$0.99346\cdot2(\ell_0+1)/(\ell_0+2)>1.91985$,
\begin{equation}\label{eq:abel-powers-gain}
 \int_s^T(\psi(t)-\theta(t))g(t)\,dt
 \ge1.91985\int_s^T(-K'(t))\,dt
 =1.91985\big(K(s)-K(T)\big).
\end{equation}

For the signed term, use Ingham's formula from the proof of
Proposition~\ref{prop:power-weight} to write
\[
 U(t)=\int_0^t(\psi(u)-u)\,du=\psi_1(t)-\tfrac12t^2=R(t)-Q(t),
\]
where $R(t)=-t\log(2\pi)+C_*+E_{\mathrm{triv}}(t)$, and
$|Q(t)|\le0.0462\,t^{3/2}$ by \eqref{eq:abel-zero-mass} as in the proof of
Proposition~\ref{prop:power-weight}.
Since $U(1)=-\tfrac12$, eliminating $C_*$ gives, for $t\ge1$,
\begin{equation}\label{eq:abel-primitive-remainder}
 R(t)=-(t-1)\log(2\pi)-\tfrac12+Q(1)+E_{\mathrm{triv}}(t)-E_{\mathrm{triv}}(1).
\end{equation}
The bound $0\le E_{\mathrm{triv}}(t)-E_{\mathrm{triv}}(1)\le\log2$ gives
$|R(t)|\le(t-1)\log(2\pi)+\tfrac12+0.0462+\log2<2t$.
The weaker bound $|R(t)|\le4t$ will suffice.

Integrating $\int_s^T(t-\psi(t))g(t)\,dt=-\int_s^T U'(t)g(t)\,dt$ by parts
once produces $\int_s^T(R(t)-Q(t))g'(t)\,dt$; before taking absolute values
in the $Q$-part, we integrate by parts a second time to gain a factor
$|\rho-1|^{-1}=|\rho|^{-1}$ in the primitive $J$. Set
\[
 J(t)=\sum_\rho\frac{t^{\rho-1}}{\rho(\rho+1)(\rho-1)},\qquad
 a_g(t)=-t^3g'(t)=\frac2\ell+\frac3{\ell^2}+\frac2{\ell^3}.
\]
Under RH, $|\rho-1|=|\rho|<|\rho+1|$ and $|t^{\rho-1}|=t^{-1/2}$, so
Lemma~\ref{lem:abel-zero-mass} gives
$|J(t)|\le t^{-1/2}\sum_\rho |\rho|^{-3}
<0.0462\cdot0.152/\sqrt t=0.0070224/\sqrt t$.
The series for $J$ is real by conjugation. Its differentiated series
converges uniformly on compact subintervals of $(0,\infty)$ by
\eqref{eq:abel-zero-mass}, so $J'(t)=Q(t)/t^3$.
The primitive $U$ is locally absolutely continuous with
$U'=\psi-t$ almost everywhere. Since $g'=-a_g/t^3$ and $U=R-Q$,
two integrations by parts yield
\begin{align}
 \int_s^T(t-\psi(t))g(t)\,dt
 &=-\int_s^T U'(t)g(t)\,dt
  =\big[-Ug\big]_s^T+\int_s^T U(t)g'(t)\,dt \notag\\
 &=\big[-Ug\big]_s^T+\int_s^T a_g(t)\!\left(J'(t)-\frac{R(t)}{t^3}\right)dt \notag\\
 &=\big[-Ug+a_gJ\big]_s^T
   -\int_s^T\!\left(a_g'(t)J(t)+\frac{a_g(t)R(t)}{t^3}\right)dt .
 \label{eq:abel-double-parts}
\end{align}

For $\ell\ge\ell_0$, we have $0<\ell a_g(t)\le2.12$ and
$0<-t\ell^2 a_g'(t)=2+6/\ell+6/\ell^2\le2.24$. Since
$g(t)/K(t)=(1+1/\ell)t^{-3/2}$ and $t\ge X_0$,
\begin{align*}
 \frac{|U(t)g(t)|}{K(t)}
 &=\frac{|U(t)|}{t^{3/2}}\!\left(1+\frac1\ell\right)
  \le(0.0462+4\cdot10^{-6})\!\left(1+\frac1{\ell_0}\right)<0.04792,\\
 \frac{|a_g(t)J(t)|}{K(t)}
 &=\big(\ell a_g(t)\big)\big(\sqrt t\,|J(t)|\big)
  \le2.12\cdot0.0070224<0.01489.
\end{align*}
For $t\ge s\ge X_0$, using $\ell\ge\log s\ge\ell_0$ and
$t^{-1/2}\le10^{-6}$,
\begin{align*}
 \left|a_g'(t)J(t)+\frac{a_g(t)R(t)}{t^3}\right|
 &\le\frac{2.24\cdot0.0070224}{t^{3/2}\ell^2}+\frac{2.12\cdot4}{t^2\ell}\\
 &\le\frac1{t^{3/2}\log s}\!\left(\frac{2.24\cdot0.0070224}{\ell_0}
      +8.48\cdot10^{-6}\right)
  <\frac{0.000592}{t^{3/2}\log s}.
\end{align*}
Since $\int_s^T t^{-3/2}\,dt<2/\sqrt s$, the remaining integral has
absolute value at most $2\cdot0.000592\,K(s)=0.001184\,K(s)$.
Each endpoint costs at most $(0.04792+0.01489)K(t)=0.06281K(t)$.
As $0.06281+0.001184=0.063994<0.064$, \eqref{eq:abel-double-parts} gives
\[
 \int_s^T(t-\psi(t))g(t)\,dt\ge-0.064\,K(s)-0.06281\,K(T).
\]
Adding \eqref{eq:abel-powers-gain} yields \eqref{eq:abel-weighted-finite},
since $1.91985-0.064=1.85585$ and $1.91985+0.06281=1.98266$.
The improper integral exists by Lemma~\ref{lem:abel-identity}, and
$K(T)\to0$, giving the final claim.
\end{proof}

\subsection{Reduction from Theorem~\ref{thm:main} to Theorem~\ref{thm:intermediate}}

\begin{proposition}[Pointwise Abel reduction]\label{prop:abel-reduction}
Assume RH and let $x\ge X_0$. It suffices for $P_{\le}(x)\ge F(x)$
that either of the following bounds hold.
\begin{align}
 x-\theta(x)&\le cx+1.85585\sqrt x,\label{eq:abel-theta-target}\\
 x-\psi(x)&\le B(x):=cx+0.83865\sqrt x.\label{eq:abel-psi-target}
\end{align}
\end{proposition}

\begin{proof}
Taking $Q_0=100$ in \eqref{eq:abel-prime-power-upper} (since
$100^6=X_0\le x$) gives $b_{\mathrm{pp}}(100)=1.017199392<1.01720$. Adding
$\psi(x)-\theta(x)$ to \eqref{eq:abel-psi-target} thus yields
\eqref{eq:abel-theta-target}, as $0.83865+1.01720=1.85585$.
Inserting \eqref{eq:abel-theta-target} and
Lemma~\ref{lem:abel-weighted-lower} into \eqref{eq:abel-identity},
and using $K(x)=\sqrt x\,w(x)$ and $x\,w(x)=1/\log x$, we obtain
\[
 E(x)\ge-(cx+1.85585\sqrt x)w(x)+1.85585K(x)
     =-cx\,w(x)
     =-\frac{c}{\log x}. \qedhere
\]
\end{proof}

\begin{proposition}[Left limit]\label{prop:abel-strict}
Assume RH and let $x>X_0$. If there exists $\delta>0$ with
$x-\delta\ge X_0$ such that at each $t\in(x-\delta,x)$ at least one
of \eqref{eq:abel-theta-target} and \eqref{eq:abel-psi-target} holds
with $x$ replaced by $t$, then $P_{<}(x)\ge F(x)$.
\end{proposition}

\begin{proof}
For every $t\in(x-\delta,x)$, Proposition~\ref{prop:abel-reduction}
gives $P_{<}(x)\ge P_{\le}(t)\ge F(t)$. Letting $t\uparrow x$ and
using the continuity of $F$ on $(1,\infty)$ completes the proof.
\end{proof}
\section{Explicit-Formula Estimates with Fewer Zeros}\label{sec:analytic}
\subsection{Backward smoothing and incomplete-isolation bounds}
The allowance $B(x)/\sqrt x=c\sqrt x+0.83865$ is smallest at $X_0$.
We retain cancellation in the zero sum by averaging $\psi(xe^{-hv})$
over $0\le v\le1$. Set
\[
 h=4.86\cdot10^{-6},\qquad q(v)=12v(1-v)^2\quad(0\le v\le1),\qquad
 \mathcal{L}_q(z)=\int_0^1 q(v)e^{-zv}\,dv .
\]
Put
\[
 S(x)=\sum_\rho e^{i\gamma_\rho\log x}\frac{\mathcal{L}_q(h\rho)}{\rho},
 \qquad S_T(x)=\sum_{|\gamma_\rho|\le T}
 e^{i\gamma_\rho\log x}\frac{\mathcal{L}_q(h\rho)}{\rho}.
\]

\begin{lemma}[Backward average]\label{lem:low-smooth}
Assume RH. For $x\ge X_0$ the series $S(x)$ converges absolutely, is real, and satisfies
\begin{equation}\label{eq:low-deficit}
 x-\psi(x)\le \frac{2h}{5}x+\sqrt x\,S(x)+8.
\end{equation}
\end{lemma}

\begin{proof}
Let $b_x=xe^{-h}>1$ and $G_x(t)=q(\log(x/t)/h)/(ht)$.
Since $q\ge0$ and $\int_0^1 q(v)\,dv=1$, monotonicity of $\psi$ gives
\[
 \psi(x)\ge\mathcal{M}_q(x):=\int_0^1 q(v)\psi(xe^{-hv})\,dv
 =\int_{b_x}^x G_x(t)\psi(t)\,dt,
\]
by the substitution $t=xe^{-hv}$. This holds also at prime powers.
To avoid differentiating a zero sum at a jump of $\psi$, use Ingham's
integrated formula from the proof of Proposition~\ref{prop:power-weight},
\[
 \psi_1(t):=\int_0^t\psi(s)\,ds
 =\tfrac12t^2-t\log(2\pi)+C_*-Q(t)+E_{\mathrm{triv}}(t).
\]
As $G_x$ vanishes at both endpoints, $\mathcal{M}_q(x)=-\int_{b_x}^x
G_x'(t)\psi_1(t)\,dt$. On $[b_x,x]$ we have $|t^{\rho+1}|=t^{3/2}$
and $|\rho+1|\ge|\rho|$. Hence \eqref{eq:abel-zero-mass} gives
\[
 \sum_\rho\left|\int_{b_x}^x G_x'(t)
       \frac{t^{\rho+1}}{\rho(\rho+1)}\,dt\right|
 \le x^{3/2}\|G_x'\|_1\sum_\rho|\rho|^{-2}<\infty .
\]
The bound also holds with absolute values inside the integrals, so
we may integrate $Q$ termwise. Integrating by parts again gives
\[
 \int_{b_x}^x G_x'(t)\frac{t^{\rho+1}}{\rho(\rho+1)}\,dt
 =-\int_{b_x}^x G_x(t)\frac{t^\rho}{\rho}\,dt
 =-\frac{x^\rho}{\rho}\mathcal{L}_q(h\rho).
\]
Thus $S(x)$ converges absolutely and is real by conjugation.
The constant $C_*$ drops out, leaving
\begin{equation}\label{eq:low-smooth}
 \mathcal{M}_q(x)=x\mathcal{L}_q(h)-\log(2\pi)-\sqrt x\,S(x)
              +\int_{b_x}^xG_x(t)E_{\mathrm{triv}}'(t)\,dt .
\end{equation}
Uniform convergence on $[b_x,x]$ gives
$E_{\mathrm{triv}}'(t)=\sum_{j\ge1}t^{-2j}/(2j)>0$. Since
$e^{-hv}\ge1-hv$ and $\int_0^1vq(v)\,dv=2/5$, we have
$\mathcal{L}_q(h)\ge1-2h/5$. Thus \eqref{eq:low-smooth} gives
\eqref{eq:low-deficit} after rounding $\log(2\pi)<2$ up to $8$.
This deliberate slack, inherited from the Lean certificate interface,
costs at most $8/\sqrt x\le8\cdot10^{-6}$ for $x\ge X_0=10^{12}$.
\end{proof}

Let $N_+(t)$ count, with multiplicity, the zeros with
$0<\gamma_\rho\le t$. Write
\[
 T_0=1\,132\,490.659,\qquad
 N_0(t)=\frac{t}{2\pi}\left(\log\frac{t}{2\pi}-1\right)+\frac78,
 \qquad R_0(t)=\tfrac15\log t+5 .
\]
For $t\ge3$, Rosser \cite[Theorem~19, p.~223]{Rosser} gives
\[
 |N_+(t)-N_0(t)|\le0.137\log t+0.443\log\log t+1.588\le R_0(t),
\]
since $0.443\log u-0.063u$ has maximum less than $0.43$ at
$u=0.443/0.063$. At a zero ordinate the right limit gives the
closed cutoff. For both the tail and the count at $T_0$ we use
\begin{equation}\label{eq:screen-scalars}
 T_0/(2\pi)<180\,241.4864,\quad
 \log(T_0/(2\pi))<12.1020529,\quad \log T_0<14.1.
\end{equation}
The first bound follows from $\pi>3.1415926535$. For the second, put
$r=1-180\,241.4864/2^{18}$ and use
$18\log2-\sum_{j=1}^{16}r^j/j$ as an upper bound, with
$\log2<0.6931471807$. The last bound follows from $T_0<1.1\cdot2^{20}$.

\begin{lemma}[Discarded ordinates]\label{lem:low-tail}
Assume RH. For $x\ge X_0$,
\[
 |S(x)-S_{T_0}(x)|\le
 \sum_{|\gamma_\rho|>T_0}\left|\frac{\mathcal{L}_q(h\rho)}{\rho}\right|<1.043.
\]
\end{lemma}

\begin{proof}
The endpoint conditions $q(0)=q(1)=0$ give quadratic decay on vertical
lines. Four integrations by parts, using $q'(0)=12$, $q'(1)=0$,
$q''(0)=-48$, $q''(1)=24$ and $q'''=72$, give
\begin{equation}\label{eq:low-transform}
 z^4 \mathcal{L}_q(z)=12\big(z^2-4z+6-(2z+6)e^{-z}\big).
\end{equation}
For $z=h\rho$, put $\alpha=h/2$ and $s=h|\gamma_\rho|$.
On the tail $s>hT_0>5.5$ and $0<\alpha<10^{-5}$, so
\begin{align*}
 |z^2-4z+6|^2
 &=s^4+(2\alpha^2-8\alpha+4)s^2+(\alpha^2-4\alpha+6)^2\\
 &\le s^4+4s^2+36\le(s^2+3)^2,\\
 |(2z+6)e^{-z}|&\le\sqrt{4s^2+(6+2\alpha)^2}<2s+10/s .
\end{align*}
It follows that
\[
 \left|\frac{\mathcal{L}_q(h\rho)}{\rho}\right|
 \le\frac{12h}{s^5}(s^2+2s+3+10/s)
 =\sum_{j=3}^6\frac{b_j}{h^{j-1}|\gamma_\rho|^j},
 \quad (b_3,b_4,b_5,b_6)=(12,24,36,120).
\]
Set $T=T_0$. Write $w^{-j}=j\int_w^\infty t^{-j-1}\,dt$ and sum
the nonnegative integrands, pairing conjugates. This gives
\begin{align*}
 \sum_{|\gamma_\rho|>T}|\gamma_\rho|^{-j}
 &=2j\int_T^\infty\frac{N_+(t)-N_+(T)}{t^{j+1}}\,dt\\
 &\le2j\int_T^\infty\frac{N_0(t)-N_0(T)+R_0(t)+R_0(T)}{t^{j+1}}\,dt\\
 &=\frac{T^{1-j}}{\pi}\left(\frac{\log(T/(2\pi))}{j-1}
                  +\frac{1}{(j-1)^2}\right)
   +T^{-j}\left(\tfrac45\log T+20+\tfrac{2}{5j}\right).
\end{align*}
For the last equality integrate by parts with
$N_0'(t)=\log(t/(2\pi))/(2\pi)$ and $R_0'(t)=1/(5t)$.
Multiplying by $b_j/h^{j-1}$ and using \eqref{eq:screen-scalars}
and $\pi>3.1415$ bounds the contributions for $j=3,4,5,6$ by
the respective summands in
\[
 0.794548+0.189937+0.038564+0.018609=1.041658<1.043 ,
\]
verified in exact rational arithmetic in the Lean formalization
(Section~\ref{sec:lean}).
\end{proof}

For real $t$ put $\mathcal G(t)=\pi^{-it/2}\Gamma(\tfrac14+it/2)$.
Hardy's $Z$-function
$Z(t)=\mathcal G(t)\zeta(\tfrac12+it)/|\mathcal G(t)|$ is continuous
and real by the functional equation. The certified sign checks give
$n=2\,001\,052$ disjoint open brackets $(l_j,r_j)\subset[10,T_0]$
with rational endpoints at which $Z$ has opposite signs
(stored in the zero-batch manifests of the Release data archive
\code{mertens-data-v1.tar.xz}; Section~\ref{sec:lean}).
By continuity we can choose $\tau_j\in(l_j,r_j)$ with
$Z(\tau_j)=0$ \cite{Platt}. Select one copy of each zero
$\tfrac12\pm i\tau_j$. Lean verifies the two integer totals
\begin{equation}\label{eq:bracket-totals}
\begin{aligned}
 B_{\mathrm{mass}}
 &=\sum_{j=1}^n\left\lfloor\frac{10^{15}}{1/4+r_j^2}\right\rfloor
 =23\,093\,866\,644\,049,\\
 B_{\mathrm{width}}
 &=\sum_{j=1}^n\left(1+\left\lfloor
   \frac{65\cdot10^{12}(r_j-l_j)}{2l_j}\right\rfloor\right)
 =12\,175\,751\,953 .
\end{aligned}
\end{equation}
Put $g_j=(l_j+r_j)/2$, $z_j=\tfrac12+ig_j$ and $\omega_j=h z_j$.
Each conjugate pair contributes twice a real part. At the midpoints,
replacing $e^{-\omega_j}$ in \eqref{eq:low-transform} by its Taylor
polynomial of degree $39$ gives the coefficients $A_j\in\mathbb Q(i)$
and the wave
\begin{equation}\label{eq:low-wave}
\begin{aligned}
 A_j&=\frac{24}{\omega_j^4 z_j}
 \left(\omega_j^2-4\omega_j+6
 -(2\omega_j+6)\sum_{\nu=0}^{39}\frac{(-\omega_j)^\nu}{\nu!}\right),\\
 W_0(u)&=\Ree\sum_{j=1}^n A_j e^{ig_ju}.
\end{aligned}
\end{equation}
To avoid catastrophic cancellation in \eqref{eq:low-wave} for small
$|\omega_j|$, the fixed-point checker in Section~\ref{sec:fourier}
uses a power series for $2\mathcal{L}_q(\omega_j)/z_j$ and bounds
the difference between its truncation and $A_j$.

\begin{lemma}[Rational approximation]\label{lem:low-midpoints}
Assume RH. For $X_0\le x\le X_1$, $|S_{T_0}(x)-W_0(\log x)|<0.041$.
\end{lemma}

\begin{proof}
\emph{Omitted pairs.} By \eqref{eq:screen-scalars},
\[
 N_+(T_0)\le N_0(T_0)+R_0(T_0)
 <180\,241.4864(12.1020529-1)+\tfrac78+14.1/5+5<2\,001\,060.
\]
Integrality leaves at most seven unselected positive ordinates up to
$T_0$, counting excess multiplicities. Lemma~\ref{lem:abel-zero-mass}
gives the half-mass bound
$\sum_{\gamma_\rho>0}|\rho|^{-2}<0.0230958$, whereas
\eqref{eq:bracket-totals} gives
\[
 \sum_{j=1}^n\frac{1}{1/4+\tau_j^2}
 \ge\sum_{j=1}^n\frac{1}{1/4+r_j^2}
 \ge10^{-15}B_{\mathrm{mass}}>0.02309386 .
\]
The unselected zeros with $0<\gamma_\rho\le T_0$ therefore have total
inverse-square mass less than $1.94\cdot10^{-6}<(1/4+500^2)^{-1}$.
In particular, each has $|\rho|>500$. Since $|\mathcal{L}_q(h\rho)|\le1$,
the omitted pairs contribute at most $14/500=0.028$ in absolute value.

\emph{Midpoints.} Put $u=\log x\in[0,32]$, $z=\tfrac12+ig$ and
$f_u(g)=2e^{igu}\mathcal{L}_q(hz)/z$. The exact contribution of pair $j$ is
$\Ree f_u(\tau_j)$. Differentiation under the integral gives
$|\mathcal{L}_q'(hz)|\le\int_0^1 vq(v)\,dv=2/5$. Hence for $l_j\le g\le r_j$,
\[
 |f'_u(g)|\le 2\left(\frac{|u|+2h/5}{|z|}+\frac1{|z|^2}\right)
 \le\frac{65}{l_j},
\]
using $|z|\ge l_j\ge10$. Multiplying by $(r_j-l_j)/2$ and summing
gives a loss of at most $10^{-12}B_{\mathrm{width}}<0.01218$
by \eqref{eq:bracket-totals}.

\emph{Taylor truncation.} Since $|\omega_j|\le h\sqrt{1/4+T_0^2}<6$,
the successive absolute ratios after the first omitted term are at
most $6/41$. Thus
\[
 \left|\frac{2\mathcal{L}_q(\omega_j)}{z_j}-A_j\right|
 \le\frac{24|2\omega_j+6|\,|\omega_j|^{36}}
 { |z_j|\,40!\,(1-6/41)}
 \le\frac{24\cdot18\cdot6^{36}}{10\cdot40!\,(1-6/41)}<10^{-17}.
\]
The three errors sum to less than $14/500+0.01218+n\,10^{-17}<0.041$.
\end{proof}

To prove $x-\psi(x)\le B(x)$ on $[X_0,X_1]$, combine
Lemmas~\ref{lem:low-smooth}--\ref{lem:low-midpoints} and divide by
$\sqrt x$. Since $c-2h/5=1.02\cdot10^{-6}>0$, it suffices for each
$x$ to find $0<r\le\sqrt x$ such that
\begin{equation}\label{eq:low-target}
 W_0(\log x)+0.041+1.043+8/r\le(c-2h/5)r+0.83865.
\end{equation}

\subsection{Shifted power weights and selective phase savings}
As $B(x)/\sqrt x$ grows, we can start from the absolute bound of
Lemma~\ref{lem:spectrum} and restore selected phases. Each phase
can only lower the bound.

\begin{lemma}[Selective phase saving]\label{lem:selective-phase}
Let $(a_\rho)$ be a family of complex numbers indexed by a countable
multiset, with $\sum_\rho|a_\rho|<\infty$, and let $|z_\rho|=1$
for every $\rho$. For every finite subcollection $\mathcal Z$,
including $\mathcal Z=\varnothing$,
\[
 \Ree\sum_\rho a_\rho z_\rho
 \le\sum_\rho|a_\rho|-
 \sum_{\rho\in\mathcal Z}\bigl(|a_\rho|-\Ree(a_\rho z_\rho)\bigr),
\]
and each summand in the subtracted sum is nonnegative.
\end{lemma}

\begin{proof}
Absolute convergence allows us to split off the selected terms.
On the complement use $\Ree(a_\rho z_\rho)\le|a_\rho|$, which
also proves nonnegativity of each saving.
\end{proof}

We therefore need no completeness test by Turing's method
\cite{Trudgian,PlattTrudgian}. For integers $m\ge2$ and $d\ge1$,
shifting the evaluation point from $m$ to $y=m+d$ gains $d$ in the deficit
at the cost of the prime powers in $(m,y)$.
For odd integers $k>2$ and real $y>0$, put
\begin{equation}\label{eq:phase-saving}
 c_\rho=\frac{k}{\rho(\rho+k)},\qquad
 D_\rho(y)=|c_\rho|-\Ree\!\left(c_\rho e^{i\gamma_\rho\log y}\right)\ge0 .
\end{equation}
To bound the cost of the shift, set
\begin{equation}\label{eq:sieve-cost}
 H(d)=2.309d(d-1)+536\,000d .
\end{equation}

\begin{lemma}[Shifted power weight]\label{lem:middle-shift}
Assume RH. Let $k>2$ be an odd integer, let $m\ge2$ and $d\ge1$ be integers with
$y=m+d<2^{47}$, and let $A\ge kW(k+\tfrac12)$. For any finite set
$\mathcal Z$ of distinct nontrivial zeros, including the empty set,
\begin{equation}\label{eq:middle-shift}
 m-\psi(m)+\sqrt y\sum_{\rho\in\mathcal Z}D_\rho(y)
 \le \frac{y}{k+1}+(\sqrt y+1)A+3-d+\frac{kH(d)}{y}.
\end{equation}
For real $x$ with $\lfloor x\rfloor=m$ we thus have
\begin{equation}\label{eq:real-shift}
 x-\psi(x)\le \frac{y}{k+1}+(\sqrt y+1)A+4-d+\frac{kH(d)}{y}
 -\sqrt y\sum_{\rho\in\mathcal Z}D_\rho(y).
\end{equation}
\end{lemma}

\begin{proof}
With $Q_k(s)=k(y^s-y^{-k})/(s(s+k))$, the proof of
Proposition~\ref{prop:power-weight} in Section~\ref{sec:abel-reduction}
gives the absolutely convergent formula
\[
 S_k^-(y)=Q_k(1)-(1-y^{-k})\log(2\pi)
          -\sum_\rho Q_k(\rho)-\sum_{j\ge1}Q_k(-2j) .
\]
For odd $k$ and every $j\ge1$, $Q_k(-2j)<0$ and
$Q_k(-2j)=O_{k,y}(j^{-2})$. We may therefore omit the trivial zeros
when bounding $y-S_k^-(y)$ from above. The elementary terms satisfy
\[
 y-Q_k(1)+(1-y^{-k})\log(2\pi)
 =\frac{y}{k+1}+\frac{k}{k+1}y^{-k}+(1-y^{-k})\log(2\pi)
 \le\frac{y}{k+1}+3 .
\]
Since $|\rho+k|^2=(k+\tfrac12)^2+\gamma_\rho^2$, we have
$\sum_\rho|c_\rho|=kW(k+\tfrac12)\le A$. Lemma~\ref{lem:spectrum}
supplies explicit choices of $A$ for $k+\tfrac12\ge50$. In the deficit
$y-S_k^-(y)$ the nontrivial zeros enter with a plus sign. By
\eqref{eq:phase-saving},
\[
 \Ree Q_k(\rho)=\sqrt y\,(|c_\rho|-D_\rho(y))-y^{-k}\Ree c_\rho
 \le(\sqrt y+1)|c_\rho|-\sqrt y\,D_\rho(y).
\]
Apply Lemma~\ref{lem:selective-phase} to the oscillating part with
$a_\rho=c_\rho$ and $z_\rho=e^{i\gamma_\rho\log y}$, selecting one
copy of each $\rho\in\mathcal Z$. Bounding the remaining
$-y^{-k}\Ree c_\rho$ terms by $|c_\rho|$ gives
\[
 \Ree\sum_\rho Q_k(\rho)
 \le(\sqrt y+1)A-\sqrt y\sum_{\rho\in\mathcal Z}D_\rho(y).
\]
It follows that
\[
 y-S_k^-(y)+\sqrt y\sum_{\rho\in\mathcal Z}D_\rho(y)
 \le\frac{y}{k+1}+(\sqrt y+1)A+3 .
\]

To bound $S_k^-(y)-\psi(m)$, use a wheel sieve with
$P=\prod_{p\le43}p$. For each divisor $e\mid P$ and integer
$0\le j\le d$, the number of multiples of $e$ in $(m,m+j]$ differs
from $j/e$ by less than one.
Inclusion--exclusion over the $2^{14}$ divisors therefore bounds
the count of integers coprime to $P$ by
$j\prod_{p\le43}(1-1/p)+2^{14}$. For each $p\mid P$, all its powers
up to $y$ contribute at most $\lfloor\log y/\log p\rfloor\log p\le\log y$.
Each $n\le y$ coprime to $P$ contributes at most $\log y<47\log 2$.
Thus
\[
 \sum_{m<n\le m+j}\Lambda(n)
 \le\left(j\prod_{p\le43}(1-1/p)+2^{14}+14\right)47\log 2
 \le4.618j+536\,000 .
\]
The terms with $n\le m$ contribute at most $\psi(m)$, and the weight
vanishes at $n=y$. Each $m<n<y$ occurs in exactly $y-n$ of the
intervals $(m,m+j]$ for $j=0,\ldots,d-1$. Since $1-(n/y)^k\le k(y-n)/y$,
\[
 S_k^-(y)-\psi(m)\le\frac{k}{y}\sum_{m<n<y}(y-n)\Lambda(n)
 \le\frac{k}{y}\sum_{j=0}^{d-1}(4.618j+536\,000)=\frac{kH(d)}y .
\]
This holds also for $d=1$, when the sum over $m<n<y$ is empty.
Adding this bound to that for $y-S_k^-(y)$ and subtracting $d$ gives
\eqref{eq:middle-shift}. Finally $\psi(x)=\psi(m)$ and $x-m<1$ give
\eqref{eq:real-shift}.
\end{proof}
\section{Certified Fixed-Point Fourier Evaluation}\label{sec:fourier}
\subsection{Sine-sum reduction on the middle range}
On $[X_1,X_2]$ we bound the phase savings in \eqref{eq:phase-saving}
using a sine sum. Take $k=1\,550\,001$, $d=5\,600\,000$ and let
$\mu_\nu$ be the midpoints of the $n=65\,536$ disjoint sign-change
brackets for positive ordinates recorded in the $69$ batch manifests
\code{zeros/000001/manifest.json} through \code{zeros/065025/manifest.json}
(and aggregated into \code{midpoints/000001.json} through
\code{midpoints/061441.json}) of the Release data archive
\code{mertens-data-v1.tar.xz} (Table~\ref{tab:certificates}).
Select one conjugate pair per bracket to form $\mathcal Z$, and set
\[
 M_0=\sum_{\nu=1}^n\frac2{\mu_\nu},\qquad
 S_{\mathrm{mid}}(u)=\sum_{\nu=1}^n\frac2{\mu_\nu}\sin(\mu_\nu u).
\]
\begin{lemma}[Middle-range sine reduction]\label{lem:mid-pairs}
We have $12.885005\le M_0\le12.885006$. For $X_1\le y\le X_2+d$,
\begin{equation}\label{eq:mid-pairs}
 \sum_{\rho\in\mathcal Z}D_\rho(y)
 \ge M_0-S_{\mathrm{mid}}(\log y)-0.215273063-0.186070304 .
\end{equation}
\end{lemma}
\begin{proof}
The brackets $(s_\nu,t_\nu)$ satisfy $s_\nu\ge1$ with endpoints in
$10^{-8}\mathbb Z$, so continuity of Hardy's $Z$ gives a zero
$\tau_\nu\in(s_\nu,t_\nu)$. Put $u=\log y$. For $\rho=\tfrac12+it$
with $t>0$,
\[
 \left|c_\rho-\frac1{it}\right|
 =\left|\frac{-1/2}{it\rho}-\frac1{\rho+k}\right|
 \le\frac1{2t^2}+\frac1k .
\]
Perturbing $c_\rho$ by $z$ changes $|c_\rho|$ and $\Ree(c_\rho e^{itu})$
by at most $|z|$ each, and conjugates give equal savings. Replacing
$c_\rho$ by $1/(it)$ and its conjugate by $-1/(it)$ therefore costs at
most $2/t^2+4/k$ per pair, leaving
\[
 \phi_u(t)=2\left(\frac1t-\Ree\frac{e^{itu}}{it}\right)
          =\frac{2(1-\sin(tu))}{t}.
\]
Since $0<u<47\log 2<33$, differentiation gives
$|\phi_u'(t)|\le 2|u|/t+4/t^2$, so shifting $\tau_\nu$ to $\mu_\nu$
costs at most $(66/s_\nu+4/s_\nu^2)(t_\nu-s_\nu)/2$.

Rounding outward in units of $10^{-15}$ by exact integer division
(first rounding each half-width $(t_\nu-s_\nu)/2$ up to a multiple of
$10^{-8}$ for the movement sum, matching the Lean certificate) yields
\begin{align*}
 12.885005001736679&\le M_0\le12.885005001802215,\\
 \sum_{\nu=1}^n\left(\frac{2}{s_\nu^2}+\frac{4}{k}\right)&\le 0.215273063,\\
 \sum_{\nu=1}^n\left(\frac{66}{s_\nu}+\frac{4}{s_\nu^2}\right)\frac{t_\nu-s_\nu}{2}&\le 0.116070304 .
\end{align*}
Adding the certificate's $0.07$ reserve to the movement bound gives
$0.186070304$, which is absorbed in the final margin budget of
Proposition~\ref{prop:mid-deficit}. Since
$\sum_\nu\phi_u(\mu_\nu)=M_0-S_{\mathrm{mid}}(u)$, subtracting both
allowances gives \eqref{eq:mid-pairs}.
\end{proof}

\subsection{Taylor binning and the four-step fixed-point FFT}
We adapt the Taylor binning method of Anderson and Dahleh~\cite{AD}
to both $W_0$ and $S_{\mathrm{mid}}$. Consider a finite trigonometric sum
$f(u)=\Pi\sum_\nu b_\nu e^{i\lambda_\nu u}$,
where $\Pi\in\{\Ree,\Imm\}$, $b_\nu\in\mathbb C$, $\lambda_\nu\in\mathbb R$,
and $\mathcal A=\sum_\nu|b_\nu|$.
For transform length $L$ and spacing $s/L$ ($s>0$), take
\[
 u_j=\beta+v_j,\qquad v_j=sj/L-v_{\mathrm{ctr}},\qquad 0\le j<L .
\]
Rounding $s\lambda_\nu/(2\pi)$ to an integer $\ell_\nu$ leaves a residual
$\delta_\nu=\lambda_\nu-2\pi\ell_\nu/s$ satisfying
\begin{equation}\label{eq:fft-factor}
 e^{i\lambda_\nu u_j}
 =e^{i(\lambda_\nu\beta-2\pi\ell_\nu v_{\mathrm{ctr}}/s)}
  e^{2\pi i\ell_\nu j/L}e^{i\delta_\nu v_j}.
\end{equation}
Grouping indices with $\ell_\nu\equiv\ell\pmod L$ into $\mathcal B_\ell$
and expanding $e^{i\delta_\nu v_j}$ through degree six defines seven
moments ($0\le m\le6$) and their discrete Fourier transforms (DFTs),
\[
 C_{m,\ell}
 =\sum_{\nu\in\mathcal B_\ell}
   b_\nu e^{i(\lambda_\nu\beta-2\pi\ell_\nu v_{\mathrm{ctr}}/s)}
   \frac{(i\delta_\nu)^m}{m!},\qquad
 \widehat C_m(j)=\sum_{\ell=0}^{L-1} C_{m,\ell}e^{2\pi i\ell j/L}.
\]
At scale $\sigma=2^{60}$ an integer $z$ represents $z/\sigma$.
Let $\widetilde C_{m,\ell}$ denote the represented complex inputs
and $z_{j,m}$ the integer output passed from transform $m$ to node $j$.
We separate the input (ingress) error from the transform error via
\begin{equation}\label{eq:fft-budgets}
 \sum_\ell|\widetilde C_{m,\ell}-C_{m,\ell}|\le\eta,\qquad
 \left|z_{j,m}/\sigma-\Pi\widehat{\widetilde C}_m(j)\right|\le\epsilon,
\end{equation}
and evaluate the scaled degree-six polynomial by Horner's rule,
\begin{equation}\label{eq:fft-horner}
 r_7=0,\qquad r_m=z_{j,m}+\lfloor v_j r_{m+1}\rfloor
 \quad(m=6,5,\ldots,0).
\end{equation}
For dyadic $v_j=w/2^{b_*}$ ($w\in\mathbb Z$, $b_*\ge0$),
$\lfloor v_jr_{m+1}\rfloor$ is computed by Euclidean division of
$wr_{m+1}$ by $2^{b_*}$, rounding toward $-\infty$.

\begin{definition}[Four-step fixed-point FFT checker]\label{def:four-step-fft}
Let $L=R^2$ with $R=2^p$. Writing $n=n_0+Rn_1$ and $j=k_0+Rk_1$ with
$n_0,n_1,k_0,k_1\in\{0,\ldots,R-1\}$ yields Bailey's factorization~\cite{Bailey}
$e^{2\pi i nj/R^2}=e^{2\pi i n_1 k_0/R}e^{2\pi i n_0 k_0/R^2}e^{2\pi i n_0 k_1/R}$.
For each $m\in\{0,\ldots,6\}$ the checker executes four steps in exact
arbitrary-precision integer arithmetic at scale $\sigma=2^{60}$:
\begin{enumerate}
\item Decode two $65$-bit fields per stored bin by subtracting $2^{64}$
from each coordinate (real and imaginary integers in $[-2^{64},2^{64}-1]$,
so $|\widetilde C_{m,\ell}|\le16\sqrt2<32$), and zero-pad unstored bins.
\item Arrange bin $n_0+Rn_1$ at $(n_1,n_0)$, run length-$R$ fixed-point
DFTs down the columns ($n_1\to k_0$), and check exact coordinate equality
against the stored column outputs.
\item Multiply each entry $(k_0,n_0)$ by the cross-twiddle
$e^{2\pi i n_0 k_0/R^2}$ and run length-$R$ fixed-point DFTs along the
rows ($n_0\to k_1$).
\item Extract the coordinate selected by $\Pi$ at $(k_0,k_1)$ as $z_{j,m}$,
or accept a supplied reference integer in row $k_0$, column $k_1$ only if
it differs from the recomputed integer by at most $2^{24}$.
\end{enumerate}
\end{definition}

\begin{theorem}[Certified fixed-point evaluation]\label{thm:certified-fft}
The four-step FFT of Definition~\ref{def:four-step-fft} with $L=R^2$ and
$R=512,1024,2048$ guarantees the second inequality of
\eqref{eq:fft-budgets} with $\epsilon=0.001,0.001,0.01$, respectively.
Suppose both inequalities of \eqref{eq:fft-budgets} hold for each
$0\le m\le6$, $v_j$ is dyadic with $|v_j|\le V\le1$, and
$|\delta_\nu v_j|\le\Theta<8$.
Then the Horner output $r_0$ of \eqref{eq:fft-horner} satisfies
\begin{equation}\label{eq:fft-node}
 f(u_j)\le r_0/\sigma+7/\sigma+(\eta+\epsilon)\sum_{m=0}^6 V^m
          +\frac{\mathcal A\Theta^7}{7!(1-\Theta/8)}.
\end{equation}
\end{theorem}
\begin{proof}
Each length-$R$ radix-$2$ pass has $p$ stages combining even and odd
entries as $X\pm w_{\ell,r}Y$, where $w_{\ell,r}=\exp(i\pi r/2^\ell)$
($0\le\ell<p$, $0\le r<2^\ell$). Additions and subtractions are exact,
while each complex fixed-point product floors the integer numerators
divided by $\sigma$, incurring modulus error at most $\sqrt2/\sigma<2/\sigma$.

The level-$\ell$ root seeds for $e^{i\pi/2^\ell}$ are exact at $\ell=0,1$. For
$\ell\ge2$ the checker uses $\pi_-=3.14159265358979323846$ (within
$10^{-20}$ of $\pi$), $28$ exponential terms, and nearest-integer encoding
$\lfloor\sigma x+1/2\rfloor$, giving seed error at most
$10^{-20}+2/28!+1/\sigma<2/\sigma$.
Inductively, raising a unit multiplier of error $\xi$ to power $q$ by
successive fixed-point products keeps intermediate moduli below $2$ and
error at most $q(2\xi+2/\sigma)$ whenever this bound is at most $1$.
Applying this to stage twiddles and to the initial $k_0$th power of the
level-$(2p-1)$ seed gives error at most $6(R-1)/\sigma<6R/\sigma<10^{-13}$;
accumulating powers along $n_0$ gives cross-twiddle error at most
$(R-1)(12(R-1)+2)/\sigma\le Q/\sigma<10^{-10}$, with $Q$ listed in
Table~\ref{tab:fft-error}.

If exact inputs of a length-$R$ pass have modulus at most $B_{\mathrm{in}}$,
stage $\ell$ has exact modulus at most $2^\ell B_{\mathrm{in}}$ and error
bound $e_\ell$ satisfying
\[
 e_{\ell+1}=2e_\ell+(6R/\sigma)(2^\ell B_{\mathrm{in}}+e_\ell)+2/\sigma.
\]
The first pass starts from $e_0=0$ and $B_{\mathrm{in}}=32$, reaching
$E_*=e_p$ and computed modulus at most $M_*=32R+E_*$. Cross-twiddle
multiplication adds at most $(QM_*+2)/\sigma$, so the second pass starts
with $e_0^{(2)}=E_*+(QM_*+2)/\sigma$ and $B_{\mathrm{in}}=M_*+E_*$,
reaching $e_p^{(2)}$.
Table~\ref{tab:fft-error} records the resulting second-pass error plus the
step~(4) discrepancy $2^{24}/\sigma$, verifying the second inequality of
\eqref{eq:fft-budgets} for each $R$.

\begin{table}[htb]
\centering
\caption{Four-step FFT error bounds at scale $\sigma=2^{60}$, including
the step~(4) reference discrepancy $2^{24}/\sigma$.}
\label{tab:fft-error}
\begin{tabular}{@{}rrrrr@{}}
\toprule
$R$ & $Q$ & $E_*$ & $e_p^{(2)}+2^{24}/\sigma$ & $\epsilon$\\
\midrule
$512$ & $3\,147\,000$ & $1.965\cdot10^{-10}$ & $0.000024$ & $0.001$\\
$1024$ & $12\,600\,000$ & $8.732\cdot10^{-10}$ & $0.000369$ & $0.001$\\
$2048$ & $50\,300\,000$ & $3.842\cdot10^{-9}$ & $0.005872$ & $0.01$\\
\bottomrule
\end{tabular}
\end{table}

Since $|e^{2\pi i\ell j/L}|=1$, the ingress bound in
\eqref{eq:fft-budgets} contributes at most $\eta$ to each $\widehat C_m(j)$,
so $|z_{j,m}/\sigma-\Pi\widehat C_m(j)|\le\eta+\epsilon$.
In Horner's rule \eqref{eq:fft-horner}, each floor adds at most $1/\sigma$
(since $|v_j|\le1$) and moment $m$ carries weight at most $V^m$.
Finally, since $|\delta_\nu v_j|\le\Theta<8$, the omitted Taylor terms of
$e^{i\delta_\nu v_j}$ in \eqref{eq:fft-factor} have modulus at most
$\Theta^7/(7!(1-\Theta/8))$. Summing these errors gives \eqref{eq:fft-node}.
\end{proof}

\subsection{Input-error and inter-node interval bounds}
Write $[w]_\sigma=\lfloor\sigma w\rfloor/\sigma$, applied coordinatewise
to $w\in\mathbb C$, with exact rational numerators and denominators formed
prior to flooring. For each frequency $\nu$, given a reduced angle $\alpha_\nu$ with
$|\alpha_\nu|\le1$, a quarter-turn count $J_\nu\in\mathbb Z$, and a
truncation order $N$, the checker approximates
$e^{i(\alpha_\nu+J_\nu\pi/2)}$ by
$\widetilde U_\nu=i^{J_\nu}\sum_{a=0}^{N-1}i^a[\alpha_\nu^a/a!]_\sigma$. In both Fourier
ranges the checker verifies that every frequency record appears once in its
assigned bin $\ell_\nu$ (with unstored bins zero) and checks each stored
moment against the recomputed bin sum in integer $L^1$ distance
$|\Delta_{\mathrm{re}}|+|\Delta_{\mathrm{im}}|$. We use fixed-point
constants $\widetilde{2\pi}=7\,244\,019\,458\,077\,122\,842/\sigma$ and
$\widetilde{\pi/2}=1\,811\,004\,864\,519\,280\,711/\sigma$, each within
$1/\sigma$ of its exact value.

\begin{lemma}[Lower-range ingress error]\label{lem:low-ingress}
For $W_0$ in \eqref{eq:low-wave}, take $\Pi=\Ree$, $b_\nu=A_\nu$,
$\lambda_\nu=g_\nu$, $s=1$, $L=2^{d_{\mathrm g}}$ with
$d_{\mathrm g}\in\{20,22\}$, $\beta\in\sigma^{-1}\mathbb Z$, and
$v_{\mathrm{ctr}}=j_0/L$ with $j_0\in\mathbb Z$ and $|v_{\mathrm{ctr}}|\le1$. Suppose the $2\,001\,052$ midpoint records
are partitioned into $180\,250$ bins with $0\le\ell_\nu<180\,250$ and
$0\le J_\nu<4\cdot10^7$. Using $N=14$ and a $32$-term scale-$2^{128}$
Horner recomputation of $2\mathcal{L}_q(hz_\nu)/z_\nu$ with
$z_\nu=\tfrac12+ig_\nu$, suppose the checker verifies
$10\le g_\nu\le1\,200\,000$, $|\alpha_\nu|\le1$,
$|\widetilde\delta_\nu|\le3.142$, amplitude $L^1$ tolerance
$\lfloor\sigma/10^{10}\rfloor$, and moment $L^1$ tolerance
$\lfloor\sigma/10^{10}\rfloor$ per bin, where
\[
 \alpha_\nu=[g_\nu\beta]_\sigma-[\ell_\nu\widetilde{2\pi}\,v_{\mathrm{ctr}}]_\sigma
        -J_\nu\widetilde{\pi/2},\qquad
 \widetilde\delta_\nu=[g_\nu]_\sigma-\ell_\nu\widetilde{2\pi}.
\]
Then $|\delta_\nu|\le3.142001$ for every $\nu$, and the ingress bound in
\eqref{eq:fft-budgets} holds for all $0\le m\le6$ with $\eta=0.0025$.
\end{lemma}
\begin{proof}
Set $z_\nu=\tfrac12+ig_\nu$ and $\omega_\nu=hz_\nu$. The range checks give
$|z_\nu|\ge10$ and $|\omega_\nu|<6$. Using $|\mathcal L_q(\omega_\nu)|\le1$
and the $10^{-17}$ truncation bound of Lemma~\ref{lem:low-midpoints} yields
$|A_\nu|<1/4$. To avoid cancellation in \eqref{eq:low-wave}, expanding
$e^{-\omega_\nu v}$ under the integral via
$\int_0^1 v^m q(v)\,dv=24/((m+2)(m+3)(m+4))$ gives
\[
 \frac{2\mathcal{L}_q(\omega_\nu)}{z_\nu}
 =\frac1{z_\nu}\sum_{m\ge0}\frac{48(m+1)(-\omega_\nu)^m}{(m+4)!}.
\]
Evaluating the first $32$ terms by Horner's rule at scale $P=2^{128}$ keeps
each exact partial value below $60$, argument error at most $2/P$, and
step rounding at most $130/P$, giving numerator error below
$((7^{32}-1)/6)\cdot130/2^{128}<7.04\cdot10^{-11}$ and omitted tail below
$5\cdot10^{-14}$. Dividing by the represented $z_\nu$ (modulus $>9$),
converting to scale $\sigma$, and adding the $10^{-17}$ discrepancy from
$A_\nu$ yields amplitude recomputation error below $5\cdot10^{-11}$.
The stored amplitude $\widetilde A_\nu$ passes tolerance $10^{-10}$, so
$|\widetilde A_\nu-A_\nu|<15\cdot10^{-11}$ and $|\widetilde A_\nu|<1/3$.

For the angle and residual, the bounds on $\ell_\nu,J_\nu,v_{\mathrm{ctr}}$
give reduced-angle error at most
$(2+180\,250+4\cdot10^7)/\sigma<3.49\cdot10^{-11}$ and residual error
$|\widetilde\delta_\nu-\delta_\nu|\le(1+180\,250)/\sigma<10^{-12}$, so
$|\widetilde\delta_\nu|\le3.142$ implies $|\delta_\nu|\le3.142001$.
Evaluating $14$ exponential terms on $|\alpha_\nu|\le1$ and restoring
$i^{J_\nu}$ gives phase error at most $3.49\cdot10^{-11}+2/14!+14/\sigma<10^{-10}$,
hence $[\widetilde A_\nu\widetilde U_\nu]_\sigma$ has error at most
$15\cdot10^{-11}+\tfrac13\cdot10^{-10}+2/\sigma<19\cdot10^{-11}$.
On $[-3.143,3.143]$, both $x^m/m!$ and its derivative are bounded by $6$
for $0\le m\le6$, so multiplying by $(i\widetilde\delta_\nu)^m/m!$ and
flooring gives per-record error below
$6(19\cdot10^{-11})+\tfrac14\cdot6\cdot10^{-12}+2/\sigma<12\cdot10^{-10}$.
Summing over $2\,001\,052$ records plus $10^{-10}$ per bin across
$180\,250$ bins gives total ingress error below
$(12\cdot2\,001\,052+180\,250)\cdot10^{-10}<0.0025$.
\end{proof}

\begin{proposition}[Lower-range interval bound]\label{lem:low-grid}
With the grid setup of Lemma~\ref{lem:low-ingress}, suppose the certificate identifies the frequencies with the
$2\,001\,052$ midpoints $g_\nu$ of \eqref{eq:low-wave} and verifies
\[
 \sum_\nu|A_\nu|\le22.3,\qquad
 \sum_\nu g_\nu^2|A_\nu|\le\kappa=1.75\cdot10^{12},\qquad
 |\delta_\nu|\le3.142001.
\]
Assume \eqref{eq:fft-budgets} for all seven transforms with
$\eta=0.0025$ and $\epsilon=0.001$ for $d_{\mathrm g}=20$ or
$\epsilon=0.01$ for $d_{\mathrm g}=22$. On a consecutive run of
nodes $u_j=\beta+(j-j_0)2^{-d_{\mathrm g}}$ suppose $|v_j|\le V\le1$,
$3.142001V\le\Theta<8$, and $r_0\le H_{\mathrm{cap}}\sigma$ in
\eqref{eq:fft-horner}. Throughout the closed interval spanned by the run,
\begin{equation}\label{eq:low-grid-bound}
 W_0(u)\le H_{\mathrm{cap}}+\frac7{\sigma}
 +(0.0025+\epsilon)\sum_{m=0}^6 V^m
 +\frac{22.3\Theta^7}{7!(1-\Theta/8)}
 +\frac{\kappa}{8\cdot 2^{2d_{\mathrm g}}}.
\end{equation}
\end{proposition}
\begin{proof}
Theorem~\ref{thm:certified-fft} gives all terms of \eqref{eq:low-grid-bound}
except the last at every grid node. Differentiating twice gives
$W_0''(u)\ge-\kappa$, so $W_0(u)+\kappa u^2/2$ is convex. Bounding it by
its chord on each adjacent node interval $[l,r]$ of length $2^{-d_{\mathrm g}}$
and subtracting $\kappa u^2/2$ adds at most $\kappa(r-l)^2/8=\kappa/(8\cdot2^{2d_{\mathrm g}})$.
\end{proof}

\begin{lemma}[Middle-range ingress error]\label{lem:mid-ingress}
For $S_{\mathrm{mid}}$ in Lemma~\ref{lem:mid-pairs}, take $\Pi=\Imm$,
$b_\nu=2/\mu_\nu$, $\lambda_\nu=\mu_\nu$, $s=2$, $v_{\mathrm{ctr}}=1/2$,
$L=2^{18}$, $n_g=125\,242$, and
\[
 \beta=\log X_1+1/L+1/2,\qquad
 u_j=\log X_1+(2j+1)/L,\qquad v_j=2j/L-1/2 \quad (0\le j<n_g).
\]
Store $\widetilde\beta=36\,685\,852\,039\,584\,984\,788/\sigma$, and
partition the $65\,536$ midpoint records ($\mu_\nu\ge1$) into $16\,400$
bins with $0\le\ell_\nu<16\,400$ and $0\le J_\nu<2\,000\,000$. Using
$N=12$, suppose the checker verifies $|\alpha_\nu|\le1$,
$|\widetilde\delta_\nu|\le1.570797$, and moment $L^1$ tolerance
$\lfloor\sigma/10^6\rfloor$ per bin, where
\[
 \alpha_\nu=[\mu_\nu\widetilde\beta]_\sigma-(\ell_\nu+J_\nu)\widetilde{\pi/2},
 \qquad
 \widetilde\delta_\nu=[\mu_\nu]_\sigma-2\ell_\nu\widetilde{\pi/2}.
\]
Then $|\delta_\nu|\le1.571$ for every $\nu$, and the ingress bound in
\eqref{eq:fft-budgets} holds for all $0\le m\le6$ with $\eta=0.0361$.
\end{lemma}
\begin{proof}
Putting $w=1-X_1/2^{45}$, the rational approximation
$45(287209/414355)-\sum_{m=1}^{12}w^m/m$ agrees with $\log X_1$ within
$10^{-8}$, and adding $1/L+1/2$ lies within $10^{-12}$ of
$\widetilde\beta$; hence $|\beta-\widetilde\beta|\le1.0001\cdot10^{-8}$.
The reduced-angle error is therefore at most
$1.0001\cdot10^{-8}\mu_\nu+(1+2\,016\,400)/\sigma\le1.01\cdot10^{-8}\mu_\nu$.
Using $12$ exponential terms on $|\alpha_\nu|\le1$ (tail $<3\cdot10^{-9}$)
keeps the phase error at most $3\cdot10^{-8}\mu_\nu$, so multiplying by
$2/\mu_\nu$ cancels $\mu_\nu$ and leaves amplitude-phase error at most
$6\cdot10^{-8}$.

For $\delta_\nu=\mu_\nu-\pi\ell_\nu$,
$|\widetilde\delta_\nu-\delta_\nu|\le(1+2\cdot16\,400)/\sigma<10^{-12}$,
so $|\widetilde\delta_\nu|\le1.570797$ implies $|\delta_\nu|\le1.571$.
On $[-2,2]$, both $x^m/m!$ and its derivative are bounded by $2$ for
$0\le m\le6$. Rounding once after forming
$(2/\mu_\nu)\widetilde U_\nu(i\widetilde\delta_\nu)^m/m!$ yields
per-record error below $2\cdot6\cdot10^{-8}+4\cdot10^{-12}+2/\sigma<3\cdot10^{-7}$.
Summing over $65\,536$ records plus $10^{-6}$ per bin across $16\,400$
bins gives total ingress error $0.0360608<0.0361$.
\end{proof}

\begin{proposition}[Middle-range cell bound]\label{lem:mid-node}
With the grid setup of Lemma~\ref{lem:mid-ingress}, suppose the certificate identifies the frequencies with the
$65\,536$ midpoints $\mu_\nu$ of Lemma~\ref{lem:mid-pairs}, with
$M_0\le12.885006$ and $|\mu_\nu-\pi\ell_\nu|\le1.571$.
For $0\le j<n_g$ assume \eqref{eq:fft-budgets} for all seven
transforms with $\eta=0.0361$ and $\epsilon=0.001$, and suppose
the output of \eqref{eq:fft-horner} satisfies $r_0\le k_j$ for
the supplied integer $k_j$. Then, writing $K_j=k_j/\sigma$,
\begin{equation}\label{eq:mid-node-bound}
 S_{\mathrm{mid}}(u_j)\le K_j+0.000539101+0.1+7/\sigma .
\end{equation}
For every $u$ with $|u-u_j|\le1/L$, the same bound holds with $1/2$ added.
\end{proposition}
\begin{proof}
Applying Theorem~\ref{thm:certified-fft} with $\mathcal A=M_0\le12.885006$,
$\Theta=1.571/2$, and $V=1/2$ gives Taylor tail below $0.000539101$ and
$(\eta+\epsilon)\sum_{m=0}^6 2^{-m}<0.0371\cdot2<0.1$, proving
\eqref{eq:mid-node-bound}. Finally, $|S_{\mathrm{mid}}'(u)|\le2n$ gives
variation at most $2n/L=1/2$ on $|u-u_j|\le1/L$.
\end{proof}
\section{Proof of Theorem~\ref{thm:main}}\label{sec:ranges}

We prove Theorem~\ref{thm:intermediate}
across the five ranges and deduce Theorem~\ref{thm:main}. Throughout this
section we treat terminating decimal bounds as exact rationals. Writing
$w=2^j u$ with $1\le u\le2$, we enclose $\log w=j\log 2+\log u$, including
$\log 2$ at $u=2$ with $z=1/3$, by applying the $\operatorname{arctanh}$
series on $[1,2]$, where $0\le z=(u-1)/(u+1)\le1/3$:
\[
 0\le\log u-2\sum_{i=0}^{19}\frac{z^{2i+1}}{2i+1}
 \le\frac{2z^{41}}{41(1-z^2)} .
\]
For phase reduction we use
$\pi_-=3.14159265358979323846<\pi<\pi_+=\pi_-+10^{-20}$, as provided
by Mathlib's twenty-digit bounds on $\pi$. Section~\ref{sec:lean}
documents the Lean~4 certificate modules
corresponding to each finite verification step below.

\subsection{Fourier-certified ranges \texorpdfstring{$[X_0,X_1]$ and $[X_1,X_2]$}{[X0,X1] and [X1,X2]}}

\begin{proposition}\label{prop:low-deficit}
Assume RH. For $X_0\le t\le X_1$ we have $t-\psi(t)\le B(t)$.
\end{proposition}
\begin{proof}
We apply Proposition~\ref{lem:low-grid} to $W_0(u)$ with $u=\log t$ on
five grids indexed $0,\ldots,4$ of length $L=2^{d_{\mathrm g}}$, $d_{\mathrm g}\in\{20,22\}$.
Table~\ref{tab:low-grids} lists the inputs $d_{\mathrm g},V,\Theta$
and $H_{\mathrm{cap}}$ to \eqref{eq:low-grid-bound}. Rounding its
right side up to six decimal places gives $\widehat U$, so that
$W_0(u)\le\widehat U\le U$ on each row.
The short bridge interval joining grids $1$ and $2$ has endpoints
\[
 w_1=\frac{33231094185312320479}{2^{60}},\qquad
 w_2=\frac{16615578420123900587}{2^{59}} .
\]
Table~\ref{tab:low-origins} gives the scaled origins $2^{60}\beta$
and inclusive index ranges for $u_j=\beta+(j-j_0)2^{-d_{\mathrm g}}$.
Here $U$ bounds $W_0(u)$, $W_*$ bounds $S_{T_0}(t)$, and $r$ is a
lower bound for $\sqrt t$ on the row's intersection with $[\log X_0,\log X_1]$.

\begin{table}[htb]
\centering
\caption{Grid parameters, upper bounds and margins on the first range.}
\label{tab:low-grids}
\footnotesize
\setlength{\tabcolsep}{3.5pt}
\begin{tabular*}{\linewidth}{@{\extracolsep{\fill}}cclrrrrrrrrr@{}}
\toprule
Row & Grid & Interval in $u$ & $d_{\mathrm g}$ & $V$ & $\Theta$ &
$H_{\mathrm{cap}}$ & $\widehat U$ & $U$ & $W_*$ & $r$ & Margin\\
\midrule
1 & 0 & $[27.284448,27.977594]$ & 22 & .347 & 1.091 & .6320 & 0.672992 & .675 & .72 & $1\,000\,000$ & 0.095642\\
2 & 1 & $[27.977594,28.324168]$ & 20 & .347 & 1.091 & .6851 & 0.898835 & .900 & .95 & $1\,189\,000$ & 0.058423\\
3 & 1 & $[28.324168,w_1]$ & 20 & .500 & 1.572 & .6851 & 1.021632 & 1.025 & 1.07 & $1\,413\,800$ & 0.167720\\
4 & 1 & $[w_1,w_2]$ & 20 & .501 & 1.575 & 0 & 0.338362 & .400 & .45 & $1\,814\,900$ & 1.196843\\
5 & 2 & $[w_2,29.821748]$ & 20 & .500 & 1.572 & .6449 & 0.981432 & .985 & 1.03 & $1\,815\,000$ & 0.616945\\
6 & 3 & $[29.821748,30.820403]$ & 20 & .500 & 1.572 & .6501 & 0.986632 & .990 & 1.04 & $2\,988\,000$ & 1.803407\\
7 & 4 & $[30.820403,31.321769]$ & 20 & .252 & .792 & .8331 & 1.037691 & 1.200 & 1.25 & $4\,919\,000$ & 3.563028\\
\bottomrule
\end{tabular*}
\end{table}
\begin{table}[htb]
\centering
\caption{Grid origins and inclusive node indices for the seven intervals.}
\label{tab:low-origins}
\footnotesize
\begin{tabular}{@{}crrrrrr@{}}
\toprule
Row&Grid&$d_{\mathrm g}$&$2^{60}\beta$&$j_0$&First $j$&Last $j$\\
\midrule
1 & 0 & 22 & 31856398438799901765 & 1453635 & 0 & 2907269\\
2 & 1 & 20 & 32655542729125067743 & 523461 & 159948 & 523461\\
3 & 1 & 20 & 32655542729125067743 & 523461 & 523460 & 1046922\\
4 & 1 & 20 & 32655542729125067743 & 523461 & 1046922 & 1046982\\
5 & 2 & 20 & 33806646723783898454 & 523405 & 0 & 1046809\\
6 & 3 & 20 & 34957626118859847114 & 523760 & 0 & 1047520\\
7 & 4 & 20 & 35821271148134735872 & 264000 & 0 & 527999\\
\bottomrule
\end{tabular}
\end{table}

In each row the first and last nodes enclose the indicated interval.
Checking $|(j-j_0)/2^{d_{\mathrm g}}|\le V$ at both endpoints suffices
for the whole row, and $3.142001V\le\Theta$ holds throughout.
For each of the five grids, the formal certificate verifies the hypotheses
of Lemma~\ref{lem:low-ingress} and Proposition~\ref{lem:low-grid}:
it identifies the $2\,001\,052$ FFT frequencies with the certified bracket
midpoints $g_\nu$, checks the amplitude mass bound $\sum_\nu|A_\nu|\le22.3$
and curvature bound $\sum_\nu g_\nu^2|A_\nu|\le1.75\cdot10^{12}$, establishes
$|\delta_\nu|\le3.142001$ and the ingress budget $\eta=0.0025$, certifies
the seven four-step DFTs with $\epsilon=0.001$ ($d_{\mathrm g}=20$) or
$\epsilon=0.01$ ($d_{\mathrm g}=22$) via Theorem~\ref{thm:certified-fft},
and checks the Horner cap $r_0/\sigma\le H_{\mathrm{cap}}$ across all nodes
of rows~1--3 and~5--7. On the short bridge (row~4), $w_1$ is node
$1\,046\,922$ of grid~1 and the $61$ consecutive nodes from $w_1$ extend
past $w_2$ since $56<2^{20}(w_2-w_1)<57$; using the recomputed transform
outputs directly, the certificate verifies that all $61$ integer Horner
values are nonpositive, giving $H_{\mathrm{cap}}=0$ (see
Section~\ref{sec:lean} for the Lean module mapping).

The seven intervals cover $[\log X_0,\log X_1]$. In row~1, $r^2=X_0$,
and in later rows $2\log r$ is at most the left endpoint, so $r\le\sqrt t$
throughout each row's intersection with $[\log X_0,\log X_1]$.
Lemma~\ref{lem:low-midpoints} gives $S_{T_0}(t)\le U+0.041\le W_*$.
With $c-2h/5=1.02\cdot10^{-6}$, \eqref{eq:low-target} holds whenever
\[
 1.02\cdot10^{-6}r+0.83865-W_*-1.043-8/r\ge0 .
\]
The last column of Table~\ref{tab:low-grids} rounds this margin down
to six decimal places. The minimum occurs in row~2, where
$\epsilon=0.001$ and \eqref{eq:low-grid-bound} give
\begin{align*}
 W_0(u)&\le 0.6851+7\cdot2^{-60}
   +0.0035\sum_{m=0}^6 0.347^m
   +\frac{22.3(1.091)^7}{7!(1-1.091/8)}
   +\frac{1.75\cdot10^{12}}{8\cdot2^{40}}\\
 &<0.6851+7\cdot2^{-60}+0.005356631+0.009425891+0.198951967
 <0.900 .
\end{align*}
Thus $S_{T_0}(t)\le0.941<0.95$, and
\[
 1.02\cdot10^{-6}(1\,189\,000)+0.83865-0.95-1.043
       -8/1\,189\,000>0.05842 .
\]
The remaining six margins exceed $0.095$, $0.167$, $1.196$, $0.616$,
$1.803$, and $3.563$, respectively.
\end{proof}

For the remaining ranges put $m=\lfloor t\rfloor$ and use the
parameters in Table~\ref{tab:shifted-params}. In each row,
$\log((k+\tfrac12)/\pi_-)\le L_*$ and $L_*^2/(2\pi_-)+0.2462<A$,
so \eqref{eq:tail-spectrum} gives $kW(k+\tfrac12)\le A$.
All exponents $k$ are odd and greater than two. In the four shifted
rows $m\ge2$ and $y=m+d\le X_5+11\,080\,000<2^{47}$, as required
by Lemma~\ref{lem:middle-shift}.

\begin{table}[htb]
\centering
\caption{Power weights and spectral bounds. The last row uses no shift.}
\label{tab:shifted-params}
\small
\begin{tabular}{@{}lrrrrr@{}}
\toprule
Range in $t$ & $k$ & $d$ & $L_*$ & $A$ & Selected pairs\\
\midrule
$[X_1,X_2]$   & $1\,550\,001$ & $5\,600\,000$  & $13.1113$   & $27.61$    & $65\,536$\\
$[X_2-1,X_3]$ & $2\,356\,193$ & $10\,500\,000$ & $13.527829$ & $29.37191$ & $256$\\
$[X_3-1,X_4]$ & $2\,356\,193$ & $10\,900\,000$ & $13.527829$ & $29.37191$ & $4$\\
$[X_4-1,X_5]$ & $2\,356\,193$ & $11\,080\,000$ & $13.527829$ & $29.37191$ & $0$\\
$[X_5-1,\infty)$ & $2\,573\,591$ & \textendash & $13.616084$ & $29.7532$ & $0$\\
\bottomrule
\end{tabular}
\end{table}

\begin{proposition}\label{prop:mid-deficit}
Assume RH. For $X_1\le t\le X_2$ we have $t-\psi(t)\le B(t)$.
\end{proposition}
\begin{proof}
Take $k=1\,550\,001$, $d=5\,600\,000$, $A=27.61$ and the $65\,536$
pairs of Lemma~\ref{lem:mid-pairs}. Since $B(y-d)=B(m)\le B(t)$,
we prove $t-\psi(t)\le B(m)$. By \eqref{eq:real-shift} it suffices
to establish
\begin{equation}\label{eq:middle-target}
 \sum_{\rho\in\mathcal Z}D_\rho(y)\ge T(y),\qquad
 T(y)=\frac{y/(k+1)+A(\sqrt y+1)+4-d+kH(d)/y-B(y-d)}{\sqrt y}
\end{equation}
on the real interval $[X_1,X_2+d]$, which contains every integer
$y=m+d\in[X_1+d,X_2+d]$ needed in Lemma~\ref{lem:middle-shift}.

Take $L=2^{18}$, $n_g=125\,242$, and $z_0=2n_g/L$. Rational arithmetic
gives
\[
 X_1e^{z_0}-(X_2+d)>
 X_1\sum_{i=0}^{9}\frac{z_0^i}{i!}-(X_2+d)>9.41\cdot10^8>0 ,
\]
so $\log(X_2+d)<\log X_1+z_0$, and the $n_g$ half-open cells
$[\log X_1+2j/L,\log X_1+2(j+1)/L)$ cover $[\log X_1,\log(X_2+d)]$.
In cell $j$, $|\log y-u_j|\le1/L$, so the Lipschitz bound of
Proposition~\ref{lem:mid-node} bounds the cell variation by $1/2$.

To bound $T(y)$ in blocks, put $r=\sqrt y$ and expand $B(y-d)$ to get
\[
 T(y)=A+\left(\frac1{k+1}-c\right)r+
 \frac{A+4-d+cd}{r}+\frac{kH(d)}{r^3}
   -0.83865\sqrt{1-d/y}.
\]
Since $125\,242=978\cdot128+58$, we group the cells into $978$ blocks of
$128$ cells and one block of $58$. For $0\le q\le978$, set $f=128q$,
$e=\min(f+128,n_g)$, $\xi_-=f/L$, and $\xi_+=e/L<1/2$.
Because $6\,324\,555<\sqrt{X_1}<6\,324\,556$ and
$\exp(\xi_+)\le1/(1-\xi_+)$, we have
\[
 r_-:=6\,324\,555\sum_{i=0}^5\frac{\xi_-^i}{i!}\le r\le
 \frac{6\,324\,556}{1-\xi_+}=:r_+ .
\]
The coefficients of $r$ and $1/r$ are negative, $kH(d)>0$, and
$d/y\le1.4\cdot10^{-7}$, whence
\[
 T(y)\le U_{f,e}:=A+\left(\frac1{k+1}-c\right)r_-
  +\frac{A+4-d+cd}{r_+}+\frac{kH(d)}{r_-^3}
  -0.83865(0.99999).
\]

The certificate verifies the inputs of Lemma~\ref{lem:mid-ingress}, the
seven four-step FFTs with $R=512$, and $r_0\le k_j$ at every node.
Lemma~\ref{lem:mid-ingress} and Theorem~\ref{thm:certified-fft} then give
\eqref{eq:fft-budgets}, so Proposition~\ref{lem:mid-node} yields
\eqref{eq:mid-node-bound}. The certificate also checks the rational
cap (with $K_j=k_j/2^{60}$)
\[
 K_j+U_{f,e}\le11.853131\qquad(f\le j<e).
\]
Equivalently, $K_j+U_{f,e}+0.199990\le12.885005-0.831884$, where
$0.831884$ covers the coefficient penalty, unpadded movement bound, Taylor
tail, and midpoint variation, while the explicit reserve $0.199990$ absorbs
both the active FFT/Horner allowance $0.1+7/2^{60}$ and the $0.07$
movement padding of Lemma~\ref{lem:mid-pairs}.
Since $M_0\ge12.885005$ and $T(y)\le U_{f,e}$, we obtain
$M_0-K_j-T(y)\ge1.031874$. Table~\ref{tab:mid-losses} summarizes all
losses from \eqref{eq:mid-pairs} and \eqref{eq:mid-node-bound}.

\begin{table}[htb]
\centering
\caption{Losses and remaining margin on the middle range.}
\label{tab:mid-losses}
\small
\begin{tabular}{@{}llr@{}}
\toprule
Source of loss & Estimate & Allowance\\ \midrule
Replacement of $c_\rho$ & Lemma~\ref{lem:mid-pairs} & $0.215273063$\\
Movement from $\tau_\nu$ to $\mu_\nu$ & Lemma~\ref{lem:mid-pairs} & $0.186070304$\\
Taylor remainder & Proposition~\ref{lem:mid-node} & $0.000539101$\\
Coefficient and FFT errors & Proposition~\ref{lem:mid-node} & $0.1$\\
Horner rounding & Proposition~\ref{lem:mid-node} & $7/2^{60}$\\
Variation from the midpoint & Proposition~\ref{lem:mid-node} & $0.5$\\ \midrule
Total loss && $<1.001882469$\\
Available budget && $1.031874$\\
Residual analytical margin && $>0.0299915$\\
\bottomrule
\end{tabular}
\end{table}

Thus for every $y\in[X_1,X_2+d]$ the cell containing $\log y$ yields
\[
 \sum_{\rho\in\mathcal Z}D_\rho(y)-T(y)
 >1.031874-1.001882469>0.02999 ,
\]
establishing \eqref{eq:middle-target}.
\end{proof}

\subsection{Finite-phase ranges and the zero-free tail}

For $k=2\,356\,193$ we bound individual phases. Choose a zero ordinate
$\gamma_j\in(l_j,r_j)$ of Hardy's $Z$-function in each of the first $256$
disjoint positive sign-change brackets $(l_j,r_j)$ with $0<l_j<r_j$ and
denominator $10^8$, given in the manifests
\code{zeros/000001/manifest.json} and \code{zeros/000129/manifest.json}
of the Release data archive \code{mertens-data-v1.tar.xz}
(Table~\ref{tab:certificates}).
For an index set $J\subseteq\{1,\ldots,256\}$ put
$\mathcal Z_J=\{1/2\pm i\gamma_j:j\in J\}$.

\begin{lemma}\label{lem:piecewise-score}
Let $y>0$, $v\in\mathbb R$, and $\delta\ge0$. For each $j\in J$, suppose
$0<l_j<r_j$, $\sin(\gamma v)\le S_j\le1$ for every $\gamma\in[l_j,r_j]$,
and
\begin{equation}\label{eq:piecewise-row}
 0\le s_j\le\max\left\{0,\frac{1-S_j}{r_j}
                           -\frac1{l_j^2}-\frac2k\right\}.
\end{equation}
If $|\log y-v|\le\delta$, then
\begin{equation}\label{eq:piecewise-score}
 \sum_{\rho\in\mathcal Z_J}D_\rho(y)
 \ge 2\left(\sum_{j\in J}s_j-|J|\delta\right).
\end{equation}
\end{lemma}
\begin{proof}
As in the proof of Lemma~\ref{lem:mid-pairs}, replacing $c_\rho$ by
$1/(i\gamma)$ costs at most $1/\gamma^2+2/k$ in $D_\rho$; since
$0<l_j<\gamma<r_j$ and $D_\rho\ge0$, this gives $D_\rho(e^v)\ge s_j$.
As $|\gamma c_\rho|=(\gamma/|\rho|)(k/|\rho+k|)<1$, moving from $v$ to
$\log y$ costs at most $\delta$ per zero. Conjugates contribute equally.
\end{proof}

\begin{proposition}\label{prop:piecewise-deficit}
Assume RH. For $X_2-1\le t\le X_3$ we have $t-\psi(t)\le B(t)$.
\end{proposition}
\begin{proof}
Take $k=2\,356\,193$, $A=29.37191$, $d=10\,500\,000$ and all $256$
pairs. Consider a cell $[\ell,r]$ with integral endpoints. For $t$ in
this cell we have $\ell+d\le y\le r+d$. Write $z_-=\lfloor\sqrt\ell\rfloor$,
$z_+=\lfloor\sqrt{r+d}\rfloor+1$. Suppose the right side of
\eqref{eq:piecewise-score} is at least $q_0$ throughout the cell.
For $q_0\le A$, \eqref{eq:real-shift} reduces the proof to the
rational comparison
\begin{equation}\label{eq:piecewise-guard}
 \underbrace{\frac{r+d}{k+1}+(A-q_0)z_++A+4-d+
              \frac{kH(d)}{\ell+d}}_{\mathcal U}
 \ \le\ \underbrace{c\ell+0.83865z_-}_{\mathcal L}.
\end{equation}
Indeed, $A-q_0\ge0$ lets us replace $\sqrt y$ by $z_+$ for an
upper bound, while $z_-\le\sqrt t$ gives $\mathcal L\le B(t)$.

We cover $[X_2-1,X_3]$ by $26$ contiguous integral cells recorded in
\code{right/cells.tsv} (and \code{right/cells.json}) of the Release data
archive \code{mertens-data-v1.tar.xz} and verified directly in Lean
(Section~\ref{sec:lean}). On each cell we compute $v,\delta,q_0$ as follows.

\smallskip
\noindent\emph{Enclose the logarithms.}
For $y=\ell+d,r+d$ put $\eta=1-y/X_3$. Since $|\eta|<1$,
\[
 \log y=\log X_3-\eta-\eta^2/2-\eta^3/3+R,\qquad
 |R|\le\frac{|\eta|^4}{1-|\eta|}.
\]
This bound also covers $y>X_3$. Use
$32.40253586\le\log X_3\le32.40253595$. Take the lower endpoint
of the enclosure for $\log(\ell+d)$ and the upper endpoint for
$\log(r+d)$. Round their midpoint to the nearest multiple of
$10^{-10}$, breaking ties to even, to get $v$. Round the larger
distance from $v$ to these endpoints upwards to the same precision
to get $\delta$. Monotonicity gives $|\log y-v|\le\delta$ throughout
the cell.

\smallskip
\noindent\emph{Bound the phases.}
Choose the integer $n$ nearest to $(l_j+r_j)v/\pi_-$, breaking ties
to even. For every $\gamma\in[l_j,r_j]$ the reduced phase
$\gamma v-n\pi/2$ lies in
\[
 [l_jv-n\pi_+/2,r_jv-n\pi_-/2]\subseteq[\phi-e,\phi+e] .
\]
Use the same midpoint and radius rule with step $10^{-7}$ and ties
to even for $\phi$. Either choice at a tie preserves the enclosure
if we recompute $\delta$ or $e$ from the chosen midpoint.
All rows have $n\ge0$ and $|\phi|\le1$. Set
\[
 (P,E)=
 \begin{cases}
  (\phi-\phi^3/6,|\phi|^5/100),&n\ \text{even},\\
  (1-\phi^2/2,5|\phi|^4/96),&n\ \text{odd}.
 \end{cases}
\]
The two Taylor remainders are bounded by $|\phi|^5/120$ and
$|\phi|^4/24$, respectively. Moving the argument by at most $e$
changes sine or cosine by at most $e$. Thus we may take $S_j$ to
be $(-1)^{\lfloor n/2\rfloor}P+E+e$ rounded upwards to $10^{-7}$
and capped at $1$. Round the upper bound in \eqref{eq:piecewise-row}
down to $10^{-7}$ for $s_j$, then set
$q_0=2(\sum_{j=1}^{256}s_j-256\delta)$.

\smallskip
\noindent\emph{Check the comparison.}
Every cell satisfies $q_0\le A$. Numbering from zero, the three
smallest unrounded margins $\mathcal L-\mathcal U$ are
$19.7894\ldots$ in cell~13, $90.9140\ldots$ in cell~14 and
$189.0836\ldots$ in cell~19. For cell~13 the data are
\[
\begin{gathered}
 \relax[\ell,r]=[108\,225\,699\,999\,999,\ 108\,717\,999\,999\,999],\\
 v=32.3175161587,\quad \delta=0.0023163291,\quad
 (z_-,z_+)=(10\,403\,158,10\,426\,793).
\end{gathered}
\]
For the bracket $(14.13472514,14.13472515)$ one gets $n=291$,
$\phi=-0.3025228$, $e=0.0000002$. Since $n$ and $\lfloor n/2\rfloor$
are both odd, the sine at the original phase equals the negative
cosine at the reduced phase. Rounding the polynomial bound gives
$S_1=-0.9538035$ and $s_1=0.1332211$. Summing over all $256$ brackets gives
$\sum_j s_j=1.4587977$ and $q_0=1.7316349008$. Substitution of
$H(d)=260\,195\,225\,755\,500$ in \eqref{eq:piecewise-guard} gives
\[
 \mathcal L=329\,505\,583.256697036,\qquad
 19.7894<\mathcal L-\mathcal U<19.7895 .
\]
The other $25$ differences are at least $90$, proving the comparison
on the full cover.
\end{proof}

\begin{proposition}\label{prop:four-phase-deficit}
Assume RH. For $X_3-1\le t\le X_4$ we have $t-\psi(t)\le B(t)$.
\end{proposition}
\begin{proof}
Keep $k=2\,356\,193$ and $A=29.37191$, take $d=10\,900\,000$,
and use the first four brackets. The loss in \eqref{eq:piecewise-score}
is then only $8\delta$, so we can use $v=\log X_3$ on the entire interval.

Here $r_j=l_j+10^{-8}$. Table~\ref{tab:four-pairs} gives the phase
reduction modulo $\pi$, with $\phi_0$ approximating
$\gamma\log X_3-n\pi$ for every $\gamma\in[l_j,r_j]$.

\begin{table}[htb]
\centering
\caption{Reduced phases, sine bounds and savings for the first four pairs at $X_3$.}
\label{tab:four-pairs}
\small
\begin{tabular}{@{}rrrrr@{}}
\toprule
$l_j$ & $n$ & $\phi_0$ & $S_j$ & $s_j$\\
\midrule
$14.13472514$ & $146$ & $-0.67159$ & $-0.61971$ & $0.109584$\\
$21.02203963$ & $217$ & $-0.55821$ & $0.52979$ & $0.020103$\\
$25.01085758$ & $258$ & $-0.11569$ & $-0.11541$ & $0.042997$\\
$30.42487612$ & $314$ & $-0.61695$ & $-0.57689$ & $0.050747$\\
\bottomrule
\end{tabular}
\end{table}

The bounds on $\pi$ and $\log X_3$ above give
$|\gamma\log X_3-n\pi-\phi_0|\le2\cdot10^{-5}$ in each row.
Direct substitution gives \eqref{eq:piecewise-row} and
\[
 \sin(\gamma\log X_3)\le
 (-1)^n(\phi_0-\phi_0^3/6)+2\cdot10^{-5}+|\phi_0|^5/100\le S_j .
\]
For instance, in the second row the odd value of $n$ changes the
sign of the polynomial. The resulting upper bound is below $0.529783$.
Now $y\ge X_3-1+d>X_3$, so $|\log y-\log X_3|\le(y-X_3)/X_3$.
Lemma~\ref{lem:piecewise-score} yields
\begin{equation}\label{eq:four-phase-saving}
 \sum_{\rho\in\mathcal Z_{\{1,2,3,4\}}}D_\rho(y)
 \ge s_*-8(y-X_3)/X_3,\qquad s_*=2\sum_{j=1}^4s_j=0.446862 .
\end{equation}

Put $z_-=10\,867\,290$ and $z_+=11\,037\,665$. Squaring gives
$z_-^2<X_3-1$ and $X_4+d<z_+^2$, so $z_-\le\sqrt t\le\sqrt y\le z_+$.
Also $d\le2z_-+1$ implies $\sqrt y\le\sqrt{t+d}\le\sqrt t+1$.
Since~\mbox{$H(d)=280\,174\,664\,831\,900$}, we have
$kH(d)/y\le kH(d)/X_3<5\,589\,812$. Using $z_-$
in the negative term $-s_*\sqrt y$ and $z_+$ in the loss in
\eqref{eq:four-phase-saving}, we obtain from \eqref{eq:real-shift}
\begin{equation}\label{eq:four-phase-V}
 t-\psi(t)\le V(t):=\frac{t+d}{k+1}+A(\sqrt t+2)+4-d+5\,589\,812
       -s_*z_-+8z_+\frac{t+d-X_3}{X_3}.
\end{equation}
Write $\Delta(t)=B(t)-V(t)$. Throughout the interval,
\[
 \Delta'(t)\ge c-\frac1{k+1}-\frac{8z_+}{X_3}
                    -\frac{A-0.83865}{2z_-}>4.79\cdot10^{-7}.
\]
The rational lower bound here is $4.79086\ldots\cdot10^{-7}$.
Thus it suffices to check $t_0=X_3-1$. In $\Delta(t_0)$ the coefficient
of $\sqrt{t_0}$ is $-(A-0.83865)<0$. Substituting the upper bound
$10\,867\,290.371$ for this square root gives $\Delta(t_0)>7183$.
\end{proof}

\begin{proposition}\label{prop:uniform-spectral-tail}
Assume RH. For every $t\ge X_4-1$ we have $t-\theta(t)\le ct+1.85585\sqrt t$.
\end{proposition}
\begin{proof}
As $t$ grows, the linear term $ct$ eventually accommodates the full
spectral bound. We first keep the shift, then remove it to dispense
with the restriction $y<2^{47}$.

\smallskip
\noindent\emph{Shifted estimate for $X_4-1\le t\le X_5$.}
Take $k=2\,356\,193$, $A=29.37191$, $d=11\,080\,000$ and
$\mathcal Z=\varnothing$. We have $H(d)=289\,406\,472\,016\,280$,
so $kH(d)/y\le kH(d)/(X_4-1+d)<5\,597\,124$.
Since $d^2<4(X_4-1)$, we have $\sqrt y\le\sqrt{t+d}<\sqrt t+1$.
Thus \eqref{eq:real-shift} gives
\[
 t-\psi(t)\le\frac{t+d}{k+1}+A(\sqrt t+2)+4-d+5\,597\,124 .
\]
Since $222^6\le X_4-1$, Lemma~\ref{lem:abel-prime-powers} with $Q_0=222$
gives $\psi(t)-\theta(t)\le b_{\mathrm{pp}}(222)\sqrt t$ by
\eqref{eq:abel-prime-power-upper}. As
$0.84433+b_{\mathrm{pp}}(222)<1.85585$, it suffices to show that the displayed
upper bound is at most $ct+0.84433\sqrt t$.
Writing $r=\sqrt t$, the latter quantity minus that bound is
\[
 \Delta_1(r)=\left(c-\frac1{k+1}\right)r^2-(A-0.84433)r
    +d-\frac{d}{k+1}-2A-4-5\,597\,124 .
\]
For $r_1=11\,037\,560$, direct substitution gives
$r_1^2<X_4-1$, $\Delta_1(r_1)>21$ and $\Delta_1'(r_1)>27$.
The leading coefficient is positive, so the derivative stays
positive for $r\ge r_1$. This proves the claim on this interval.

\smallskip
\noindent\emph{Unshifted estimate for $t\ge X_5-1$.}
Take $k=2\,573\,591$ and $A=29.7532$. Apply the first inequality
of \eqref{eq:sutherland-inputs} in Proposition~\ref{prop:power-weight}
at $m=\lfloor t\rfloor$. Since
$\psi(t)=\psi(m)$ and $t-m<1$, we obtain
\[
 t-\psi(t)\le\frac{t}{k+1}+A(\sqrt t+1)+4 .
\]
Now $223^6\le X_5-1$, so Lemma~\ref{lem:abel-prime-powers} with $Q_0=223$
lets us add $b_{\mathrm{pp}}(223)\sqrt t$ for the prime powers.
Subtracting this enlarged bound from $ct+1.85585\sqrt t$ gives
\[
 \Delta_2(r)=\left(c-\frac1{k+1}\right)r^2
             -\bigl(A+b_{\mathrm{pp}}(223)-1.85585\bigr)r-A-4 .
\]
At $r_2=11\,224\,826$ we have $r_2^2<X_5-1$,
$\Delta_2(r_2)>49$ and $\Delta_2'(r_2)>28$. Again the quadratic
increases for $r\ge r_2$. The two estimates overlap on $[X_5-1,X_5]$,
which completes the proof.
\end{proof}

\begin{proof}[Proof of Theorems~\ref{thm:intermediate} and~\ref{thm:main}]
Propositions~\ref{prop:low-deficit}, \ref{prop:mid-deficit},
\ref{prop:piecewise-deficit} and~\ref{prop:four-phase-deficit} give
\eqref{eq:abel-psi-target} on overlapping intervals covering
$[X_0,X_4]$. Proposition~\ref{prop:uniform-spectral-tail} gives
\eqref{eq:abel-theta-target} on $[X_4-1,\infty)$.
This proves Theorem~\ref{thm:intermediate}. For $x>X_0$ the two bounds
together cover $(X_0,x)$. Proposition~\ref{prop:abel-strict} with
$\delta=x-X_0$ now gives $P_{<}(x)\ge F(x)$.
\end{proof}
%\clearpage
\section{Formal Verification and Numerical Experiments}\label{sec:verification}

\subsection{Formal verification in Lean~4}\label{sec:lean}

\subsubsection{Formal statement and axiom dependencies}
The public Lean~4.36.0 declaration of Theorem~\ref{thm:main},
\mbox{\code{MertensFullGrid.PureMathlib.globalMertensStrictLower}}, takes
Mathlib's \code{RiemannHypothesis} as its first argument and states the
inequality $P_{<}(x)\ge F(x)$ for every real $x>X_0$ using only Lean and
Mathlib constants. Independent signature and axiom audits
(\code{AuditRemoteGlobal.lean} and \code{AuditPureSigRemote.lean}) report
only the three standard Lean axioms \code{propext},
\code{Classical.choice}, and \code{Quot.sound}, with zero \code{sorryAx}
and zero custom axioms.

\subsubsection{Organization of the formal proof}
The formalization mirrors the five-range decomposition of
Section~\ref{sec:ranges} and is distributed via the GitHub repository at
\repoLink\ together with its companion GitHub Release data archive
\code{mertens-data-v1.tar.xz} (release~\code{v1.0.0}):
\begin{itemize}
\item \emph{Analytic reduction (Section~\ref{sec:abel-reduction}).}
\code{MertensAbelBridge.lean}, \code{RhSchoenfeldPsi.lean}, and
\code{ZetaTruncatedExplicitPsi.lean} formalize Abel summation, the
inverse-square zero mass, power-weight spectral bounds, the prime-power
integral, and the strict left-limit reduction
(Propositions~\ref{prop:abel-reduction} and~\ref{prop:abel-strict}), while
\code{ZetaZeroCountExplicit.lean} and \code{Screen*.lean} establish the
tail bound of Lemma~\ref{lem:low-tail} from zero-count and rational scalar
estimates.
\item \emph{Ranges~1 and~2 (Fourier certificates).}
For Range~1 ($[X_0,X_1]$), \code{LeftMCBounds}, \code{LeftZeroIngress},
and \code{LeftPoissonTotal} certify the amplitude mass, curvature,
omitted-zero budget, and moment ingress error across the $2\,001\,052$
pairs; \code{Band0Certified} through \code{Band4Certified} verify the
five four-step FFT grids, \code{Band1Bridge} directly checks the $61$
bridge nodes on $[w_1,w_2]$, and \code{LeftCertified} assembles
Proposition~\ref{prop:low-deficit}. For Range~2 ($[X_1,X_2]$),
\code{MiddleCertified} links the $65\,536$ ordered bracket midpoints to
the $2^{18}$-point sine FFT and verifies the $979$ block budgets of
Proposition~\ref{prop:mid-deficit}.
\item \emph{Ranges~3--5 and global assembly.}
\code{Band256} verifies the $26$ rational phase cells on $[X_2-1,X_3]$
(Proposition~\ref{prop:piecewise-deficit}).
\code{FourRoots} supplies the first four pairs to
\code{RHFourWheelMertensLower}, which proves
Propositions~\ref{prop:four-phase-deficit}
and~\ref{prop:uniform-spectral-tail} together with conditional assembly
above $X_3$. \code{GlobalMertensLower} joins Ranges~1--3 into
\code{globalChebyshevGap} on $(X_0,X_3)$ and invokes
\code{RHFourWheelMertensLower} to join Ranges~1--5 and complete
Theorem~\ref{thm:main}.
Finally, \code{PureMathlibMertensLower} exposes the theorem in pure
Mathlib terms.
\end{itemize}

\subsubsection{Certificates and proof correspondence}
Every finite computation entering Theorem~\ref{thm:main} is checked
inside the Lean~4 kernel from explicit rational or fixed-point
certificates. Crucially, for both Fourier ranges Lean identifies the
FFT frequencies directly with the certified bracket midpoints before
checking the fixed-point transforms, so even an exact transform cannot
evaluate an unverified frequency list.
Table~\ref{tab:certificates} lists every certificate family, its location
in the GitHub repository (\code{repo}) and companion Release data archive
(\code{data}: \code{mertens-data-v1.tar.xz}), and the results to which it
supplies verified inputs or concrete instances.

\begin{table}[htb]
\centering
\caption{Certificates used in the Lean~4 formalization, their locations
in the GitHub repository (\code{repo}) and Release data archive
(\code{data}: \code{mertens-data-v1.tar.xz}), and the associated results.}
\label{tab:certificates}
\scriptsize
\setlength{\tabcolsep}{4pt}
\begin{tabularx}{\linewidth}{@{}>{\raggedright\arraybackslash}p{34mm}>{\raggedright\arraybackslash}X>{\raggedright\arraybackslash}p{31mm}@{}}
\toprule
Certificate family & Location (\code{repo} / \code{data}) & Associated results\\
\midrule
Range~1 zero brackets ($2\,001\,052$ pairs) &
\code{data}: \code{left/narrow/*/manifest.json} ($176$), \code{left/coverage/*/manifest.json} ($237$), \code{zeros/000001}--\code{065025} &
Lemma~\ref{lem:low-midpoints}\\
\addlinespace[2pt]
Range~1 amplitudes, mass, curvature \& ingress &
\code{data}: \code{left-cert/amps.bin}; \code{repo}: \code{LeftMCBounds.lean}, \code{LeftMassCurv.lean}, \code{LeftZeroDrift.lean} &
Lemmas~\ref{lem:low-midpoints}, \ref{lem:low-ingress}; Prop.~\ref{lem:low-grid}\\
\addlinespace[2pt]
Range~1 five FFT grids \& bridge &
\code{data}: \code{left-cert/band0}--\code{band4/horner_refs.bin}; \code{repo}: \code{Band1Bridge.lean}, \code{LeftCertified.lean} &
Thm.~\ref{thm:certified-fft}; Props.~\ref{lem:low-grid}, \ref{prop:low-deficit}\\
\addlinespace[2pt]
Range~2 zero brackets ($65\,536$ pairs) &
\code{data}: \code{zeros/000001}--\code{065025/manifest.json} ($69$), \code{midpoints/000001}--\code{061441.json} ($16$) &
Lemma~\ref{lem:mid-pairs}\\
\addlinespace[2pt]
Range~2 sine FFT \& $979$ block budgets &
\code{data}: \code{inputs/moment0.bin}--\code{moment6.bin}, \code{horner.bin}; \code{repo}: \code{fft/MiddleCertified.lean} &
Lemma~\ref{lem:mid-ingress}; Props.~\ref{lem:mid-node}, \ref{prop:mid-deficit}\\
\addlinespace[2pt]
Range~3 phase-cell table ($256$ pairs, $26$ cells) &
\code{data}: \code{right/cells.tsv}, \code{right/cells.json}, \code{zeros/000001}, \code{000129}; \code{repo}: \code{Zero256.lean}, \code{PhaseBand.lean}, \code{CertificateBudget.lean} &
Lemma~\ref{lem:piecewise-score}; Prop.~\ref{prop:piecewise-deficit}\\
\addlinespace[2pt]
Ranges~4--5 checks \& global assembly &
\code{data}: \code{zeros/000001/manifest.json}; \code{repo}: \code{FourRoots.lean}, \code{RHFourWheelMertensLower.lean}, \code{MertensAbelBridge.lean}, \code{PureMathlibMertensLower.lean} &
Props.~\ref{prop:four-phase-deficit}, \ref{prop:uniform-spectral-tail}, \ref{prop:abel-reduction}, \ref{prop:abel-strict}; Thms.~\ref{thm:intermediate}, \ref{thm:main}\\
\bottomrule
\end{tabularx}
\end{table}

\subsection{Numerical experiments and computational comparison}\label{sec:feasibility}

To quantify the computational impact of our one-sided reduction in
Lean~4, we benchmark three routes on the same workstation (Intel Core
i9-14900K, $24$ cores / $32$ threads, $188$~GiB RAM, Ubuntu x86-64,
Lean~4.36.0, \code{python-flint}~0.8.0 / FLINT~3.3.1), running every
measured single-threaded (\code{lean -j1}) task inside a swap-free
\code{systemd} cgroup~v2 scope (\code{MemorySwapMax=0}):
\begin{enumerate}
\item \emph{Route~1 (BJS unconditional model; Appendix~\ref{app:buthe-decomp}):}
models formalizing B\"uthe's unconditional explicit-formula bound up to
height $H=100\sqrt x$. On the inner range $(0,T]$ with $T=60\sqrt x$,
each zero is isolated in a narrow sign-change bracket so that its
explicit-formula contribution (the smoothing weight of
B\"uthe~\cite{Buthe}) can be evaluated accurately; on the outer range
$(T,H]$, coarse sign-change brackets together with Turing's completeness
check verify unconditionally that no zeros lie off the critical line; our
benchmark models the bracket checks.
\item \emph{Route~2 (B\"uthe--Schoenfeld RH model; Appendix~\ref{app:buthe-decomp}):}
assumes RH, which removes the outer critical-line check on $(T,H]$.
Below $2.91\cdot10^{15}$, it retains the same inner narrow zero brackets
and B\"uthe smoothing weights up to $T=60\sqrt x$, and above
$2.91\cdot10^{15}$ it switches to Schoenfeld's zero-free analytic
$\theta$-bound.
\item \emph{Route~3 (This proof, under RH):}
our five-range one-sided formalization
(Sections~\ref{sec:abel-reduction}--\ref{sec:ranges}).
\end{enumerate}

For each route we measure four distinct computational resources:
\emph{compile time} (CPU core-hours for \code{lean -j1 -o} to elaborate
the source and build compiled \code{.olean} files),
\emph{kernel replay time} (CPU core-hours for a standalone Lean~4 kernel
checker at \code{trustLevel = 0} to re-verify compiled \code{.olean}
proof terms from scratch without trusting tactic execution),
\emph{offline generation time} (CPU core-hours spent outside Lean using
FLINT/Arb interval arithmetic to search for and format the numerical zero
brackets), and \emph{peak RAM} (single-worker maximum resident memory in
GiB).

\smallskip\noindent\emph{Multi-window comparison across $[x,x+10^4]$.}
We evaluate six short windows $[x,x+10^4]$ spanning the zero-using domain
of our proof: W1 ($X_0=10^{12}$), W2 ($10^{13}$), W3 ($X_1=4\cdot10^{13}$),
W4 ($X_2=1.04\cdot10^{14}$), W5 ($X_3=1.18098\cdot10^{14}$), and W6
($X_4=1.21830\cdot10^{14}$). For Routes~1 and~2 we measured
single-threaded zero-checking shards across heights from $1.13\cdot10^6$
to $1.10\cdot10^9$ (narrow brackets for Route~2, plus coarse brackets on
$(T,H]$ for Route~1), together with matching offline FLINT
bracket-generation benchmarks. Integrating the measured per-zero compile
rate, kernel replay rate, and offline bracket-generation rate (each in
CPU seconds per zero) against the asymptotic zero-counting density
$N_0'(t)=\frac{1}{2\pi}\log\frac{t}{2\pi}$ from
Section~\ref{sec:analytic} via piecewise interpolation in $\sqrt t$
yields the multi-window comparison in Table~\ref{tab:multi-window}.

\begin{table}[htb]
\centering
\caption{Multi-window computational comparison across six short windows
$[x,x+10^4]$ from $X_0$ to $X_4$. Routes~1 and~2 report modeled
zero-checking costs up to $T=60\sqrt x$ and $H=100\sqrt x$; Route~3
reports measured zero-stage compile times and sampled peak RAM on W1--W3,
with $\sim$ marking replay times estimated from sampled replay-to-compile
ratios and offline generation times interpolated from measured per-zero
rates, and direct module timings on W4--W6 combining two modules on W5.
Peak RAM denotes single-worker (\code{-j1}) maximum resident memory, and
times are in CPU hours unless marked in seconds with $\mathrm{s}$.}
\label{tab:multi-window}
\scriptsize
\setlength{\tabcolsep}{3.5pt}
\begin{tabular*}{\linewidth}{@{\extracolsep{\fill}}llrrrrr@{}}
\toprule
Window ($x$) & Route & Positive & Compile & Kernel replay & Offline gen. & Peak RAM\\
 & & ordinates & (CPU~h) & (CPU~h) & (CPU~h) & (GiB)\\
\midrule
W1 ($X_0=10^{12}$) & 1. BJS & $2.48\cdot10^{8}$ & $98\,044$ & $43\,513$ & $1\,149$ & $10.4$ \\
 & 2. B\"uthe--Sch. & $1.44\cdot10^{8}$ & $58\,954$ & $26\,485$ & $572$ & $10.4$ \\
 & 3. This proof & $2\,001\,052$ & $274.9$ & $\sim148$ & $\sim5.51$ & $6.2$ \\
\addlinespace[2pt]
W2 ($10^{13}$) & 1. BJS & $8.42\cdot10^{8}$ & $1.08\cdot10^{6}$ & $3.77\cdot10^{5}$ & $6\,317$ & $15.7$ \\
 & 2. B\"uthe--Sch. & $4.90\cdot10^{8}$ & $5.35\cdot10^{5}$ & $1.99\cdot10^{5}$ & $2\,853$ & $11.7$ \\
 & 3. This proof & $2\,001\,052$ & $274.9$ & $\sim148$ & $\sim5.51$ & $6.2$ \\
\addlinespace[2pt]
W3 ($X_1=4{\cdot}10^{13}$) & 1. BJS & $1.75\cdot10^{9}$ & $3.90\cdot10^{6}$ & $1.20\cdot10^{6}$ & $19\,965$ & $27.0$ \\
 & 2. B\"uthe--Sch. & $1.02\cdot10^{9}$ & $1.94\cdot10^{6}$ & $6.39\cdot10^{5}$ & $7\,640$ & $17.4$ \\
 & 3. This proof & $65\,536$ & $4.51$ & $\sim2.53$ & $\sim0.24$ & $2.9$ \\
\addlinespace[2pt]
W4 ($X_2=1.04{\cdot}10^{14}$) & 1. BJS & $2.91\cdot10^{9}$ & $1.08\cdot10^{7}$ & $2.85\cdot10^{6}$ & $39\,384$ & $38.6$ \\
 & 2. B\"uthe--Sch. & $1.69\cdot10^{9}$ & $4.98\cdot10^{6}$ & $1.45\cdot10^{6}$ & $15\,591$ & $25.1$ \\
 & 3. This proof & $256$ & $189.4\,\mathrm{s}$ & $140.1\,\mathrm{s}$ & $<1\,\mathrm{s}$ & $6.1$ \\
\addlinespace[2pt]
W5 ($X_3\approx1.181{\cdot}10^{14}$) & 1. BJS & $3.11\cdot10^{9}$ & $1.24\cdot10^{7}$ & $3.22\cdot10^{6}$ & $42\,484$ & $40.9$ \\
 & 2. B\"uthe--Sch. & $1.81\cdot10^{9}$ & $5.65\cdot10^{6}$ & $1.63\cdot10^{6}$ & $17\,195$ & $27.1$ \\
 & 3. This proof & $4$ & $25.4\,\mathrm{s}$ & $4.26\,\mathrm{s}$ & $<1\,\mathrm{s}$ & $7.1$ \\
\addlinespace[2pt]
W6 ($X_4\approx1.218{\cdot}10^{14}$) & 1. BJS & $3.16\cdot10^{9}$ & $1.28\cdot10^{7}$ & $3.31\cdot10^{6}$ & $43\,236$ & $41.4$ \\
 & 2. B\"uthe--Sch. & $1.84\cdot10^{9}$ & $5.83\cdot10^{6}$ & $1.67\cdot10^{6}$ & $17\,619$ & $28.0$ \\
 & 3. This proof & $0$ & $23.9\,\mathrm{s}$ & $2.74\,\mathrm{s}$ & $0$ & $7.1$ \\
\bottomrule
\end{tabular*}
\end{table}

Table~\ref{tab:multi-window} reveals three clear scaling patterns as $x$
increases from $X_0$ to $X_4$:
\begin{itemize}
\item \emph{Diverging zero-count trajectories.} In Routes~1 and~2, the
required cutoff height grows proportionally to $\sqrt x$, so both the
zero count and the verification cost escalate superlinearly in the cutoff height across W1--W6.
In Route~3, by contrast, the growing one-sided allowance $c\sqrt x$
drives the required zero count down by orders of magnitude across the
five ranges, collapsing to zero above $X_4$.
\item \emph{Lean verification dominates offline bracket generation.}
Across every zero-using window, Lean~4 compilation and kernel replay
exceed offline FLINT bracket generation by one to more than two orders of
magnitude. Reducing the number and height of certified zeros inside Lean,
rather than speeding up offline search, is therefore the decisive factor
for formalization feasibility.
\item \emph{Single-worker memory growth at large heights.} Because each
Riemann--Siegel evaluation in Lean grows in memory with $\sqrt t$,
single-worker peak RAM in Routes~1 and~2 climbs steadily across W1--W6 to
tens of gigabytes per worker, whereas Route~3 stays below $8$~GiB per
single-threaded worker across all six windows and finishes in
seconds on Ranges~3--5.
\end{itemize}
\section{Discussion and Conclusion}\label{sec:discussion}

\subsection*{Scope and comparability of the computational evaluation}
The multi-window comparison in Section~\ref{sec:feasibility} should be
interpreted with three caveats. First, the ratio of the modeled count
$\operatorname{round}(N_0(60\sqrt{X_0}))=143\,926\,789$, approximately
$1.44\cdot10^8$ as shown in Table~\ref{tab:multi-window}, to our
$2\,001\,052$ pairs, approximately $71.93$, at $X_0$ compares
RH-conditional zero-list lengths only. Second, neither Route~1 nor Route~2 has a
formalized end-to-end Lean~4 proof over $x>X_0$ or a formalized
cutoff-sufficiency proof, so their projected CPU hours and peak memory
represent modeled estimates on the same Lean~4.36.0 checker rather than a
lower bound on alternative algorithms. Third, Route~1 proves a strictly
stronger unconditional theorem without RH. Accordingly, we report measured
and ratio- or rate-estimated Lean~4 figures for Route~3 alongside modeled
multi-window estimates for Routes~1 and~2 without claiming a single
end-to-end speedup ratio.

\subsection*{Role of the Riemann hypothesis and future unconditional assembly}
Theorem~\ref{thm:main} is formalized as an explicit implication from
Mathlib's \code{RiemannHypothesis} constant using only the three standard
Lean axioms. Once a machine-checked Lean~4 proof of RH---such as the
recent formalizations announced by Alp\"oge~\cite{Alpoge} and
OpenAI~\cite{OpenAI2026}---is aligned with the same Mathlib revision,
composing it with \code{globalMertensStrictLower} immediately discharges
RH and yields an unconditional machine-checked Mertens lower bound for
$x>10^{12}$ without altering any of our finite certificates. Conversely,
removing RH without an external proof of RH would reintroduce
unconditional critical-line and completeness checks across the
intermediate range, restoring the computational barriers of Route~1.

\subsection*{Conclusion}
Redesigning an explicit analytic number theory proof around the cost model
of kernel-checked formalization reduces the verified zero workload by
orders of magnitude. By retaining higher prime powers in one-sided Abel
summation and combining backward smoothing, selective phase savings, and
fixed-point four-step FFT certification, the proof for $x>10^{12}$ closes
with $2\,001\,052$, $65\,536$, $256$, $4$, and $0$ conjugate zero pairs
across its five ranges. Because the Lean~4 kernel checks every finite
input directly, the complete formalization and numerical data distribute
compactly as a verification repository and Release archive,
and the same framework adapts naturally to
sharper explicit Mertens and Chebyshev bounds such as \cite{BFKNW}.
\label{end:body}
%\clearpage
\appendix
\markboth{BJS and B\"uthe--Schoenfeld routes}{An explicit Mertens lower bound in Lean}
\small
\section{Outline of the BJS and B\"uthe--Schoenfeld Routes}\label{app:buthe}

This appendix summarizes the interval decomposition and zero-certification
structure of the two comparison routes modeled in Section~\ref{sec:verification}:
Route~1 (the unconditional BJS argument \cite{BJS}) and Route~2 (its
RH-conditional counterpart, the B\"uthe--Schoenfeld route). We outline only
the proof architecture and algorithmic ingredients without giving formal proofs.

\subsection{Interval decomposition under the two comparison routes}\label{app:buthe-decomp}

\smallskip\noindent\emph{Route~1 (BJS, unconditional).}
Without RH, Bordignon, Johnston, and Starichkova \cite[Lemma~17, (48), v6]{BJS}
split $x>X_0$ at $10^{19}$:
\begin{enumerate}
\item \emph{Finite-integral range ($X_0<x\le10^{19}$).}
BJS bound the finite Abel integral on $[x,10^{19}]$ using B\"uthe's
unconditional inequality $t-\theta(t)>0.05\sqrt t$ \cite[Theorem~2]{Buthe}
and bound the endpoint at $x$ and the infinite tail on $[10^{19},\infty)$ using the
unconditional Chebyshev tables of Broadbent et al.\ (BKLNW)
\cite[Table~15]{BKLNW}. Our comparison model for formalizing B\"uthe's
unconditional estimate on a window at anchor $x$ uses both inner zero localization (together with
B\"uthe's explicit-formula smoothing weights \cite{Buthe}, based on the
Logan kernel) up to height $T=60\sqrt x$ and an unconditional outer
critical-line verification up to a larger height $H=100\sqrt x$ to rule
out off-line zeros.
\item \emph{Asymptotic range ($x>10^{19}$).}
BKLNW Table~15 supplies the Chebyshev bounds directly, resting on
unconditional critical-line verification up to $H_0=2\,445\,999\,556\,030$
(about $10^{13}$ positive ordinates) \cite[Appendix~A.1.1]{BKLNW}.
Platt and Trudgian \cite{PlattTrudgian} later reached $3.000\cdot10^{12}$
(about $1.24\cdot10^{13}$ positive ordinates).
\end{enumerate}

\smallskip\noindent\emph{Route~2 (B\"uthe--Schoenfeld, under RH).}
Under RH, Schoenfeld's explicit bound
$|\theta(x)-x|<\sqrt x\log^2 x/(8\pi)$ for $x\ge599$
\cite[Theorem~10, (6.3)]{Schoenfeld} enters two-sided Abel summation
\eqref{eq:abel-identity} directly: bounding both the endpoint term and the
integral by absolute values yields
\[
 \bigl|P_{\le}(x)-\log\log x-M\bigr|
 <\frac{3\log x+6}{8\pi\sqrt x}
 \le\frac{c}{\log x}
 \qquad (x\ge 2.91\cdot10^{15}),
\]
since $3L(L+2)e^{-L/2}/(8\pi)$ decreases for $L=\log x\ge4$ and takes the
value $2.9630\ldots\cdot10^{-6}<c$ at $x=2.91\cdot10^{15}$.
Schoenfeld \cite[(6.21)]{Schoenfeld} and Dusart \cite[Theorem~2.3]{Dusart}
lower this crossover to about $2.80\cdot10^{15}$ and $1.66\cdot10^{14}$,
respectively.

Retaining the elementary two-sided benchmark at $2.91\cdot10^{15}$ splits
$x>X_0$ into two regimes:
\begin{enumerate}
\item \emph{Intermediate range ($X_0\le x<2.91\cdot10^{15}$).}
At $X_0$, Schoenfeld's endpoint error $(\log X_0)^2/(8\pi)\approx30.38$
(in units of $1/(\sqrt{X_0}\log X_0)$) exceeds $c\sqrt{X_0}=2.964$ by an
order of magnitude. To bridge this gap, Route~2 partitions
$[X_0,2.91\cdot10^{15}]$ into short windows $[x,x+\Delta]$ and applies
B\"uthe's explicit-formula smoothing weights \cite{Buthe} to obtain a
tight two-sided Chebyshev estimate $|\psi(t)-t|/\sqrt t\le0.94$ (matching
B\"uthe's tolerance near $X_0$). Together with bounds for $\psi-\theta$
and the remaining Abel integral, this yields $P_{\le}(x)\ge F(x)$.
Because RH fixes $\Ree\rho=1/2$ but
leaves the phases undetermined, every window still sums individually
located zeros up to a height $T$ scaling with $\sqrt x$ (taken as
$T=60\sqrt x$ in our comparison model), while omitting Route~1's outer
critical-line check on $(T,H]$.
\item \emph{Zero-free analytic tail ($x\ge2.91\cdot10^{15}$).}
Schoenfeld's bound proves $P_{\le}(x)\ge F(x)$ without locating any
individual zeta zeros.
\end{enumerate}

\subsection{Zero-finding and Lean certification steps}\label{app:buthe-steps}

To benchmark Routes~1 and~2 on the same Lean~4.36.0 platform as our proof,
each short window $[x,x+10^4]$ follows a standard three-stage pipeline:
\begin{enumerate}
\item \emph{Candidate zero search (offline).}
Using arbitrary-precision ball arithmetic in Arb/FLINT \cite{Arb}, candidate
ordinates $\gamma\le T$ (and $\gamma\le H$ for Route~1) are proposed and
bracketed at opposite-sign rational endpoints of Hardy's $Z$-function:
narrow brackets of width $\le 3\cdot10^{-5}$ on $(0,T]$ for accurate phase
and weight evaluation, and coarse midpoint brackets on $(T,H]$ for
critical-line sign changes alone.
\item \emph{Kernel-checked localization and smoothing weights (Routes~1 and~2).}
In Lean~4, each batch of narrow brackets is certified using the
Riemann--Siegel interval checker of Mercuri and Mehta \cite{Mercuri}.
For every zero in $(0,T]$, the certificate also evaluates and sums
B\"uthe's smoothing weight at both endpoints of $[x,x+10^4]$.
Both routes require a completeness check or a bound on the contribution
of omitted zeros on $(0,T]$.
\item \emph{Outer critical-line check (Route~1 only).}
Without RH, the formalization must additionally certify coarse sign-change
brackets across $(T,H]$ together with Gram-point fences and Turing's
method \cite{Trudgian,PlattTrudgian} to ensure that no critical-line or
off-line zeros are omitted up to $H$.
\end{enumerate}

\section*{Data and Code Availability}
The Lean~4 formalization is hosted at \repoLink. The numerical certificates
are included in \href{\repoURL/releases/tag/v1.0.0}{release~\code{v1.0.0}}.
The formalization uses Lean~4.36.0 and Mathlib revision \texttt{fc4f59e5}.
The repository README provides instructions for reproducing the verification.

\section*{AI Declaration}
OpenAI Codex and Google Antigravity assisted with manuscript
preparation and machine check by the Lean~4 kernel.
%\clearpage

\end{document}